\documentclass[11pt]{amsart}

\usepackage{amssymb}
\usepackage[T1]{fontenc}
\usepackage{lmodern}
\usepackage[htt]{hyphenat}
\usepackage{booktabs}
\usepackage{tikz}
\usepackage[colorlinks=true,linkcolor=blue,citecolor=blue,urlcolor=blue]{hyperref}
\hypersetup{pdftitle={Bollob\'as--Scott bisections for maximum degree five},pdfauthor={Dmitrii Iarochkin, Aleksandr Mamleev, Daniil Shapko, Artem Solganik, Egor Yurov}}

\newtheorem{theorem}{Theorem}[section]
\newtheorem{lemma}[theorem]{Lemma}
\newtheorem{proposition}[theorem]{Proposition}
\newtheorem{corollary}[theorem]{Corollary}
\newtheorem{conjecture}[theorem]{Conjecture}
\newtheorem{observation}[theorem]{Observation}
\theoremstyle{definition}
\newtheorem{definition}[theorem]{Definition}
\newtheorem{example}[theorem]{Example}
\newtheorem{remark}[theorem]{Remark}

\newtheorem{question}[theorem]{Question}

\newcommand{\cA}{\mathcal{A}}
\newcommand{\eps}{\varepsilon}
\newcommand{\Z}{\mathbb{Z}}
\newcommand{\En}{\mathcal{E}}
\newcommand{\cP}{\mathcal{P}}
\newcommand{\Gsix}{G_{18}}
\newcommand{\computed}{\textsf{[computed]}}

\begin{document}

\title[Bisections of graphs of maximum degree five]{Bollob\'as--Scott bisections for maximum degree five}
\author{Dmitrii Iarochkin}
\address[Dmitrii Iarochkin]{Central University, Moscow, Russia}
\author{Aleksandr Mamleev}
\address[Aleksandr Mamleev]{National Research Nuclear University MEPhI (Moscow Engineering Physics Institute), Moscow, Russia}
\author{Daniil Shapko}
\address[Daniil Shapko]{MIREA -- Russian Technological University, Moscow, Russia}
\author{Artem Solganik}
\address[Artem Solganik]{Technical University of Munich, Munich, Germany}
\author{Egor Yurov}
\address[Egor Yurov]{National Research Nuclear University MEPhI (Moscow Engineering Physics Institute), Moscow, Russia}
\renewcommand{\shortauthors}{D. Iarochkin et al.}

\begin{abstract}
A bisection of a graph is a partition of its vertex set into two classes whose sizes differ by at most one. Bollob\'as and Scott conjectured that every graph has a bisection in which every vertex has at most one more neighbour in its own class than in the other. Ji, Ma, Yan and Yu disproved this with graphs of maximum degree $16$. We prove the conjecture for every graph of maximum degree at most $5$; a graph on $18$ vertices of maximum degree $6$ shows that this is best possible. In particular, every $4$-regular graph has an external bisection. In fact the imbalances of the weakly external partitions form an interval of integers of one parity; this fails for a $6$-regular graph on $20$ vertices. The result is a special case of an interval theorem for two capacities per vertex, one for each colour, that sum to at least $d(v)$ and are non-negative and at least $d(v)-2$; the bound $d(v)-2$ cannot be lowered by one at a single vertex. For arbitrary degrees under the two-capacity hypotheses, admissible colourings of any intermediate charge can be found in polynomial time from two admissible end colourings; for maximum degree at most $5$ the algorithm uses $O(n^2)$ single-vertex moves. Computing the maximum attainable charge is nevertheless NP-hard already on cubic planar graphs. We also treat $1$-sums at a vertex of high degree and Cartesian products.
\end{abstract}

\maketitle

\section{Introduction}\label{sec:intro}

All graphs are finite and simple. Let $V(G)=A\cup B$ be a partition. The neighbours of a vertex in its own class are its \emph{internal} neighbours, the others its \emph{external} neighbours. Following Ban and Linial~\cite{ban-2016-internal-partitions}, the partition is \emph{external} if every vertex has at least half of its neighbours in the other class, and we call it \emph{weakly external} if every vertex $v$ has at most one more internal than external neighbour, that is, at least $(d(v)-1)/2$ external neighbours. At a vertex of even degree the two conditions coincide. A \emph{bisection} is a partition whose classes differ in size by at most one.

Bollob\'as and Scott~\cite[Conjecture~8]{bollobas-2002-judicious-partitions} conjectured that every graph has a weakly external bisection; see also~\cite[Conjecture~3.24]{scott-2005-judicious-partitions} and~\cite[display~(1.5)]{ma-2026-bisections-degree-constraints}. For regular graphs the conjecture goes back to H\"aggkvist~\cite{haeggkvist-1978-problems}, as Ji, Ma, Yan and Yu~\cite{ji-2019-judicious-bipartitions} note. They also showed that it is false: by their Proposition~1.2, $K_{5,7,9}$, of maximum degree $16$, has no weakly external bisection, and they suggest that $\lfloor(d(v)-1)/2\rfloor$ external neighbours is probably the correct lower bound. Ma and Wu note that even the weakening with an additive $O(1)$ ``remains widely open''~\cite{ma-2026-bisections-degree-constraints}. Earlier positive results concern cubic and special graphs, and $4$- and $5$-regular graphs under extra hypotheses (Section~\ref{subsec:context}).

\subsection{Results}
A $2$-colouring $\sigma\colon V(G)\to\{+1,-1\}$ is \emph{weakly external} if its colour classes form a weakly external partition. Its \emph{charge} $Q(\sigma)=\sum_v\sigma(v)$ has the parity of $n=|V(G)|$, and the classes have sizes $(n\pm Q(\sigma))/2$. Let $\cA(G)$ be the set of charges of the weakly external colourings of $G$.

\begin{theorem}\label{thm:main}
For every graph $G$ of maximum degree at most $5$ on $n$ vertices,
\[
\cA(G)=\{q\in\Z:\ q\equiv n\pmod 2,\ \min\cA(G)\le q\le\max\cA(G)\}.
\]
\end{theorem}

The set $\cA(G)$ is non-empty and symmetric about $0$ (Observation~\ref{obs:basic}), so it contains $0$ or $\pm1$.

\begin{corollary}\label{cor:weak}
Every graph of maximum degree at most $5$ has a weakly external bisection. In particular, every graph all of whose degrees lie in $\{0,2,4\}$ has an external bisection.
\end{corollary}

This contains the cases $d=4$ and $d=5$ of the regular-graph form of the conjecture (Corollaries~\ref{cor:bisection} and~\ref{cor:five}), with no connectivity or parity assumption. The bound $5$ is best possible: a connected graph $\Gsix$ with $18$ vertices, maximum degree $6$ and all degrees even has no weakly external bisection (Proposition~\ref{prop:deg6}), and $\cA(K_{2,6})=\{-4,0,4\}$ is not a parity interval (Proposition~\ref{prop:N1}). So the least maximum degree of a graph without a weakly external bisection is exactly $6$. Regularity does not rescue the interval property: a $6$-regular bipartite graph $\Theta_{20}$ on $20$ vertices has $\cA(\Theta_{20})=\{-4,0,4\}$ (Proposition~\ref{prop:theta}). Whether every $6$-regular graph has an external bisection remains open (Question~\ref{q:sixreg}).

\subsection{Colour-dependent capacities}
Let $\kappa_+,\kappa_-\colon V(G)\to\Z$, the \emph{capacities}. A colouring $\sigma$ is \emph{admissible} if every vertex $v$ has at most $\kappa_{\sigma(v)}(v)$ neighbours of its own colour. Let $\cA(G;\kappa_+,\kappa_-)$ be the set of charges of the admissible colourings, and consider, at every vertex $v$,
\begin{align*}
&\text{(H1)}\quad\kappa_+(v)+\kappa_-(v)\ge d(v),\\
&\text{(H2)}\quad\kappa_+(v)\ge\max\{0,d(v)-2\}\ \text{ and }\ \kappa_-(v)\ge\max\{0,d(v)-2\}.
\end{align*}

\begin{theorem}\label{thm:colour}
Let $G$ be a graph on $n$ vertices, of any maximum degree, and let $\kappa_+,\kappa_-\colon V(G)\to\Z$ satisfy~\textup{(H1)} and~\textup{(H2)} at every vertex. Then $\cA(G;\kappa_+,\kappa_-)$ is non-empty, and it consists of all integers $q\equiv n\pmod 2$ with $\min\cA(G;\kappa_+,\kappa_-)\le q\le\max\cA(G;\kappa_+,\kappa_-)$.
\end{theorem}

Theorem~\ref{thm:colour} is the main theorem; we prove it once, in Section~\ref{sec:proof}. The Bollob\'as--Scott capacity $\lceil d/2\rceil$ satisfies~(H1) always and~(H2) exactly when $d\le5$, so Theorem~\ref{thm:main} is the case $\kappa_\pm=\lceil d/2\rceil$ (Section~\ref{subsec:mainproof}). Hypothesis~(H2) is sharp in a strong sense: it cannot be weakened by one unit at a single vertex (stars, Remark~\ref{rem:sharp}), and the two obstructions $\Gsix$ and $K_{2,6}$ violate it only at their vertices of degree $6$, by one unit. Section~\ref{sec:consequences} derives further bisection statements; for example, every subcubic graph has a bisection $(A,B)$ with $\Delta(G[A])\le1$ and $\Delta(G[B])\le2$. The capacity $\lfloor d/2\rfloor+1$, which encodes the bound suggested by Ji, Ma, Yan and Yu, satisfies~(H2) exactly when $d\le6$. This gives the following.

\begin{corollary}\label{cor:jmyy}
Let $G$ be a graph of maximum degree at most $6$ on $n$ vertices. The charges of the colourings in which every vertex $v$ has at least $\lfloor(d(v)-1)/2\rfloor$ neighbours of the other colour form a non-empty parity interval that is symmetric about $0$. In particular $G$ has a bisection in which every vertex $v$ has at least $\lfloor(d(v)-1)/2\rfloor$ neighbours in the other class, and for odd $n$ such bisections exist with either class the larger.
\end{corollary}

The bisection part of Corollary~\ref{cor:jmyy} also follows from Corollary~\ref{cor:kstar}(b); what is new is the interval statement at maximum degree $6$ (Section~\ref{subsec:bisections}). Theorem~\ref{thm:all-degree-algo} gives polynomial-time interpolation of admissible charges for arbitrary maximum degree under~(H1)--(H2), provided admissible end colourings are given. For maximum degree at most $5$ a weakly external bisection can be found with $O(n^2)$ single-vertex moves (Corollary~\ref{cor:algo}). Computing the extreme charge, in contrast, is NP-hard even for cubic planar graphs (Proposition~\ref{prop:np-hard}). Corollary~\ref{cor:weak} also settles a case of a conjecture of Zhang and Zhang on equitable colourings (Corollary~\ref{cor:ZZ}). Theorem~\ref{thm:colour} also shows that the vertex set of every graph of minimum degree at least $2$ splits into two dominating sets of sizes $k$ and $n-k$ for every $k$ between the domination number $\gamma$ and $n-\gamma$, in particular into two dominating sets of sizes $\lfloor n/2\rfloor$ and $\lceil n/2\rceil$ (Corollary~\ref{cor:domatic}).

\emph{Composition.} Since Theorem~\ref{thm:main} needs no connectivity, gluing graphs of maximum degree at most $5$ matters only where it creates a vertex of degree at least $6$. Section~\ref{sec:comp} studies this. Fixing the colours on any set of vertices keeps the charges of the colourings that are admissible elsewhere a non-empty parity interval (Lemma~\ref{lem:pin}). We conjecture that capping the like-degree of one pinned vertex does too (Conjecture~\ref{conj:K}, supported by the historically reported small-order tests in Appendix~\ref{app:comp}), and we prove that this property passes from the blocks of a $1$-sum to the cut vertex, whatever its degree (Theorem~\ref{thm:onesum}). For a $1$-sum of graphs of maximum degree at most $5$ this reduces the interval property and the existence of a weakly external bisection to one condition on the cut vertex (Corollary~\ref{cor:onehub}). Charges multiply under Cartesian products, an easy observation that gives external bisections of some $6$-regular graphs, such as $C_a\mathbin{\square}C_b\mathbin{\square}C_c$ and the prisms over $5$-regular graphs (Corollary~\ref{cor:product}). With several capped pinned vertices the interval property fails (Example~\ref{ex:multipin}). Each of the three explicit obstructions has two vertices of degree at least $6$ at distance at most $2$ (Remark~\ref{rem:twinhubs}), and we conjecture that hubs at distance at least $3$ cause no gap (Conjecture~\ref{conj:hub}).

\emph{The method.} The proof uses only single-vertex flips. At the least level at which two sides of a gap in $\cA$ meet, no walk below that level joins them; walks of two, three and four flips around the meeting point, a bound on the charges reachable by descents, and an exchange of the meeting point exclude it (Section~\ref{subsec:idea}). The least mixing level and the barrier below it come from Liu's work on exact bisections of cubic graphs~\cite{liu-2026-exact-bisections}, and the charge bound from Hao, Luo and M\'a\v{c}ajov\'a~\cite{hao-2026-quasi-bisections-subcubic}. A mixed colouring of least energy is also the starting point of our paper on isomorphic linear-forest bisections of cubic graphs~\cite{solganik-2026-linear-forest-bisections}. Section~\ref{subsec:attribution} says exactly what is taken from them and what is new.

\emph{Organisation.} Section~\ref{sec:setup} sets up colourings, the energy and descents. Section~\ref{sec:proof} proves Theorem~\ref{thm:colour}. Section~\ref{sec:consequences} derives Theorem~\ref{thm:main}, the bisection corollaries and the partitions into dominating sets. Section~\ref{sec:deg6} proves that $5$ is sharp, Section~\ref{sec:algo} gives the algorithms, Section~\ref{sec:even} shows where the charge-window method stops at even degree $6$, and Section~\ref{sec:comp} treats $1$-sums and products. Section~\ref{sec:open} poses open problems, each backed by computed evidence. Appendix~\ref{app:ZZ} gives a second proof of Corollary~\ref{cor:ZZ}, and Appendix~\ref{app:comp} summarises the computations. No proof uses a computation; statements resting on an exhaustive computation over a finite range are marked \computed{}.

\section{Colourings, energy and descents}\label{sec:setup}

\subsection{Colourings}\label{subsec:colourings}
Let $G=(V,E)$ be a simple graph with $n$ vertices, and let $d(v)$ be the degree of $v$. A \emph{colouring} is a map $\sigma\colon V\to\{+1,-1\}$; we write $+$ and $-$ for the two colours. For $X\subseteq V$ the colouring $\sigma^X$ is obtained from $\sigma$ by reversing the colours on $X$. We write $\sigma^v=\sigma^{\{v\}}$, $\sigma^{uv}=(\sigma^u)^v$, and so on, and $-\sigma$ for the colouring with all colours reversed. Colourings $\sigma$ and $\sigma^v$ are joined by a \emph{single flip}.

The \emph{like-degree} $\ell_\sigma(v)$ is the number of neighbours $w$ of $v$ with $\sigma(w)=\sigma(v)$. The \emph{cost} $c(\sigma)=\frac{1}{2}\sum_v\ell_\sigma(v)$ is the number of monochromatic edges. The \emph{charge} is $Q(\sigma)=\sum_v\sigma(v)=2\#_+(\sigma)-n$, where $\#_+(\sigma)$ is the number of vertices of colour $+$. The colour classes have sizes $(n\pm Q(\sigma))/2$, and they form a bisection if and only if $|Q(\sigma)|\le1$.

Throughout, $\kappa_+,\kappa_-\colon V\to\Z$ are capacities, and the \emph{active capacity} of $v$ in $\sigma$ is $\kappa_\sigma(v)=\kappa_{\sigma(v)}(v)$; so $\sigma$ is admissible if and only if $\ell_\sigma(v)\le\kappa_\sigma(v)$ for every $v$. We write $\cA=\cA(G;\kappa_+,\kappa_-)$. Since $\sigma^u(v)=\sigma(v)$ for $u\ne v$,
\begin{equation}\tag{$\ast$}\label{eq:active}
\kappa_{\sigma^u}(v)=\kappa_\sigma(v)\qquad\text{whenever }u\ne v .
\end{equation}
For the Bollob\'as--Scott capacity $\kappa_\pm(v)=\lceil d(v)/2\rceil$ the admissible colourings are the weakly external ones, since $\ell\le(d-\ell)+1$ is equivalent to $\ell\le\lceil d/2\rceil$; for $\kappa_\pm(v)=\lfloor d(v)/2\rfloor$ they are the external ones. So $\cA(G)=\cA(G;\lceil d/2\rceil,\lceil d/2\rceil)$.

\begin{lemma}[flip formula]\label{lem:flip}
Let $\sigma$ be a colouring and $v$ a vertex.
\begin{enumerate}
\item[(a)] $\ell_{\sigma^v}(v)=d(v)-\ell_\sigma(v)$ and $c(\sigma^v)-c(\sigma)=d(v)-2\ell_\sigma(v)$.
\item[(b)] For a neighbour $w$ of $v$, $\ell_{\sigma^v}(w)=\ell_\sigma(w)-1$ if $\sigma(w)=\sigma(v)$, and $\ell_{\sigma^v}(w)=\ell_\sigma(w)+1$ otherwise.
\item[(c)] $\ell_{\sigma^v}(u)=\ell_\sigma(u)$ for every $u\notin N(v)\cup\{v\}$.
\item[(d)] $Q(\sigma^v)=Q(\sigma)-2\sigma(v)$.
\end{enumerate}
\end{lemma}

\begin{proof}
Only the colour of $v$ changes. Of the $d(v)$ edges at $v$, the $\ell_\sigma(v)$ monochromatic ones become bichromatic and the others become monochromatic; this gives~(a). Since $G$ is simple, a neighbour $w$ of $v$ is joined to $v$ by exactly one edge, and $v$ moves from the colour of $w$ to the other colour or the other way round; this gives~(b). Parts~(c) and~(d) are clear.
\end{proof}

\subsection{The energy}\label{subsec:energy}
From now on the capacities satisfy~(H1); hypothesis~(H2) is assumed only where it is stated. For each vertex $v$ put $a(v)=d(v)-\kappa_-(v)$ and $b(v)=\kappa_+(v)$; by~(H1), $a(v)\le b(v)$. Let $\theta(v)$ be the point of $[a(v),b(v)]$ nearest to $d(v)/2$, that is, $\theta(v)=\min\{b(v),\max\{a(v),d(v)/2\}\}$. Put
\[
t_+(v)=\theta(v),\quad t_-(v)=d(v)-\theta(v),\quad t_\sigma(v)=t_{\sigma(v)}(v),\quad h_v=d(v)/2-\theta(v),
\]
and define the \emph{energy} of a colouring $\sigma$ by
\[
\En(\sigma)=c(\sigma)+\sum_v h_v\,\sigma(v).
\]
If $\kappa_+=\kappa_-=\kappa$ with $\kappa\ge\lceil d/2\rceil$, then $a\le d/2\le b$, so $\theta=d/2$, $h\equiv0$ and $\En=c$. This covers Theorem~\ref{thm:main}, where the reader may read ``cost'' for ``energy'' throughout.

\begin{lemma}\label{lem:field}
For every vertex $v$:
\begin{enumerate}
\item[(T1)] $t_+(v)\le\kappa_+(v)$ and $t_-(v)\le\kappa_-(v)$;
\item[(T2)] $2t_\pm(v)\in\Z$; moreover, if~\textup{(H2)} holds at $v$ and $d(v)\le5$, then $t_\pm(v)\le5/2$, so that $\lfloor t_\pm(v)\rfloor\le2$.
\end{enumerate}
\end{lemma}

\begin{proof}
Since $\theta\in[a,b]$, we have $t_+=\theta\le b=\kappa_+$ and $t_-=d-\theta\le d-a=\kappa_-$. As $a$, $b$ and $d$ are integers, $2\theta\in\Z$. Now let $d(v)\le5$. There are three cases; they are exhaustive, and the last two exclude each other because $a\le b$. If $a\le d/2\le b$, then $t_+=t_-=d/2\le5/2$. If $d/2<a$, then $\theta=a$, so $t_+=d-\kappa_-\le d-\max\{0,d-2\}\le2$ by~(H2), and $t_-=\kappa_-=d-a<d/2\le5/2$. If $b<d/2$, then $\theta=b$, so $t_+=\kappa_+<d/2\le5/2$, and $t_-=d-\kappa_+\le2$ by~(H2).
\end{proof}

\begin{lemma}[flip formula for the energy]\label{lem:eflip}
For every colouring $\sigma$ and every vertex $v$, $\En(\sigma^v)-\En(\sigma)=2\bigl(t_\sigma(v)-\ell_\sigma(v)\bigr)$.
\end{lemma}

\begin{proof}
By Lemma~\ref{lem:flip}(a) the cost changes by $d(v)-2\ell_\sigma(v)$, and the linear term changes by $-2h_v\sigma(v)=-(d(v)-2\theta(v))\sigma(v)$. If $\sigma(v)=+1$, the total is $2(\theta(v)-\ell_\sigma(v))=2(t_+(v)-\ell_\sigma(v))$; if $\sigma(v)=-1$, it is $2(d(v)-\theta(v)-\ell_\sigma(v))=2(t_-(v)-\ell_\sigma(v))$.
\end{proof}

Lemmas~\ref{lem:field} and~\ref{lem:eflip} give three consequences.
\begin{enumerate}
\item[(D)] If $\ell_\sigma(v)\ge\kappa_\sigma(v)+1$, then $\En(\sigma^v)\le\En(\sigma)-2$, by~(T1).
\item[(N)] If $\ell_\sigma(w)\ge\kappa_\sigma(w)$, then $\En(\sigma^w)\le\En(\sigma)$, by~(T1).
\item[(I)] $\En(\sigma^v)-\En(\sigma)\in\Z$, by~(T2). Hence all energies lie in one coset of $\Z$.
\end{enumerate}
The proof of Theorem~\ref{thm:colour} uses $\theta$ only through~(T1), and any $\theta\in[a,b]$ would do; (T2) and~(I) are used only in the shortcut of Remark~\ref{rem:shortcut} and in Section~\ref{sec:algo}.

\subsection{Descents}\label{subsec:descents}

\begin{definition}\label{def:descent}
Let $\sigma$ be a colouring.
\begin{itemize}
\item A vertex $v$ is \emph{eligible} in $\sigma$ if $\ell_\sigma(v)\ge\kappa_\sigma(v)+1$; the flip $\sigma\to\sigma^v$ is then a \emph{descent}, and by~(D) it lowers the energy by at least $2$.
\item A colouring without eligible vertices is a \emph{sink}. The sinks are exactly the admissible colourings.
\item The flip of $v$ at $\sigma$ is \emph{lateral} if $v$ is eligible neither in $\sigma$ nor in $\sigma^v$. Then $\{\sigma,\sigma^v\}$ is a \emph{lateral pair} with \emph{pivot} $v$, and its \emph{level} is $\lambda\{\sigma,\sigma^v\}=\max\{\En(\sigma),\En(\sigma^v)\}$.
\end{itemize}
\end{definition}

If $\kappa_\pm=d/2$ at a vertex $v$ of even degree, a lateral flip of $v$ has $\ell_\sigma(v)=d(v)/2=\ell_{\sigma^v}(v)$ and does not change the cost; we then call $v$ \emph{neutral} and $\{\sigma,\sigma^v\}$ a \emph{neutral pair}.

\begin{observation}\label{obs:basic}
Let $G$ be a simple graph of any maximum degree, and let $\kappa_\pm$ satisfy~\textup{(H1)}.
\begin{enumerate}
\item[(a)] Every sequence of descents is finite, since each descent lowers the energy. Hence from every colouring some sink is reachable by a (possibly empty) sequence of descents.
\item[(b)] A colouring of minimum energy is a sink, by~(D). Hence $\cA\ne\emptyset$.
\item[(c)] A colouring of minimum cost, that is, a maximum cut, satisfies $\ell_\sigma(v)\le\lfloor d(v)/2\rfloor$ for every $v$, since otherwise flipping $v$ would lower the cost by Lemma~\ref{lem:flip}(a). So $\sigma$ and $-\sigma$ are admissible whenever $\kappa_\pm\ge\lfloor d/2\rfloor$.
\item[(d)] If $\kappa_+=\kappa_-$, then $\ell_{-\sigma}=\ell_\sigma$ and $Q(-\sigma)=-Q(\sigma)$ give $\cA=-\cA$; in particular $\cA(G)=-\cA(G)$.
\item[(e)] For every colouring $\sigma$ and vertex $v$, exactly one of the following holds: $v$ is eligible in $\sigma$; $v$ is eligible in $\sigma^v$; or $\{\sigma,\sigma^v\}$ is a lateral pair. Indeed, if $\ell_\sigma(v)\ge\kappa_\sigma(v)+1$, then $\ell_{\sigma^v}(v)=d(v)-\ell_\sigma(v)\le d(v)-\kappa_\sigma(v)-1\le\kappa_{\sigma^v}(v)-1$ by~\textup{(H1)}, so $v$ is not eligible in $\sigma^v$.
\end{enumerate}
\end{observation}

Part~(e) says that every single flip is a descent, a reversed descent, or a lateral flip; this trichotomy drives the proof. Since charges change by exactly $2$ under a single flip, one might hope to walk from an admissible colouring of charge $\max\cA$ down to one of charge $\min\cA$, one flip at a time, repairing with descents whenever the colouring stops being admissible. The repair can undo the step.

\begin{example}\label{ex:small}
(i) In $K_5$ a vertex of a colour class with $s$ vertices has like-degree $s-1$, so a colouring is weakly external if and only if both classes have at most three vertices: $\cA(K_5)=\{-1,1\}$. (ii) In the octahedron $K_{2,2,2}$ a class of size $4$ is admissible exactly when it is the union of two non-adjacent pairs, and a class of size at least $5$ never is; so $\cA(K_{2,2,2})=\{-2,0,2\}$. (iii) In $K_{1,4}$ a colouring is weakly external if and only if at most two leaves have the colour of the centre; so $\cA(K_{1,4})=\{-3,-1,1,3\}$.
\end{example}

\begin{example}\label{ex:C8}
Let $C_8^2$ be the $4$-regular graph on $\Z_8$ in which $i\sim j$ if and only if $j-i\in\{\pm1,\pm2\}$; its weakly external colourings are those in which every vertex has at most two like neighbours.

(i) \emph{$\cA(C_8^2)=\{-2,0,2\}$.} A colour class with $s\ge6$ vertices sends at most $4(8-s)$ edges to the other class, so the like-degrees of its vertices sum to at least $4s-4(8-s)>2s$. Hence $|Q|\le2$. The colouring with $+$ exactly on $\{1,2,4,6,7\}$ is weakly external (like-degrees $0,2,2,1,2,1,2,2$ at $0,\dots,7$) of charge $2$; the colouring $\tau$ with $+$ exactly on $\{0,1,3,4\}$ is weakly external (like-degrees $1,2,0,2,1,2,2,2$) of charge $0$; and $-2\in\cA$ by Observation~\ref{obs:basic}(d).

(ii) \emph{A repair that undoes the step.} Vertex $1$ is neutral in $\tau$, with like neighbours $0$ and $3$. In $\tau^1$, of charge $-2$, the like-degrees are $0,2,1,1,1,2,2,3$, so the only eligible vertex is $7$. Flipping it gives the colouring $\rho$ with $+$ exactly on $\{0,3,4,7\}$, in which every vertex has like-degree $1$. So $\rho$, of charge $0$, is the only sink reachable from $\tau^1$.
\end{example}

\section{Proof of Theorem~\ref{thm:colour}}\label{sec:proof}

\subsection{The idea}\label{subsec:idea}
Think of the $2^n$ colourings as points of a landscape in which $\sigma$ sits at height $\En(\sigma)$. Going downhill by descents from any colouring ends at a sink, an admissible colouring. Suppose that $\cA$ had a gap at $q_0$. The sinks then fall into two \emph{sides}, above and below $q_0$, and by parity charges on opposite sides differ by at least $4$. Record for each colouring the set $R(\sigma)$ of sides into which it drains. By the trichotomy, if no colouring drained to both sides and no lateral flip joined colourings draining to different sides, then $R$ would be constant along every single flip, which is absurd. Let $m$ be the lowest level at which mixing happens. Below $m$ nothing mixes: this is the \emph{barrier} (Lemma~\ref{lem:barrier}), and any walk below $m$ from one side to the other is a contradiction.

At level $m$, a colouring draining to both sides would have two exits, one towards each side, and by~(H1) taking both exits stays below $m$; so the lowest mixing is a lateral pair, a saddle (Lemma~\ref{lem:nomixed}). The barrier makes the saddle rigid: every exit at one end of the saddle is a like neighbour of the pivot with exactly one like neighbour too many (Lemma~\ref{lem:pivot}); if both ends had exits, a walk of four flips would join them below $m$ (Lemma~\ref{lem:sink}); and the end that is a sink is the higher end (Lemma~\ref{lem:top}). By~(H2), an eligible vertex has at most one neighbour of the other colour, and this gives a potential that confines the charges of the sinks reachable by descents (Lemma~\ref{lem:interval}). It shows that the non-sink end of a least saddle has at least three exits (Lemma~\ref{lem:window}). Finally, among the least saddles take one whose pivot has the fewest like neighbours at the non-sink end. Flipping an exit at both ends gives either a least saddle with one like neighbour fewer at the pivot, or a least saddle whose pivot has at most two like neighbours, by~(H2); both are impossible (Lemma~\ref{lem:exchange}). If the pivot has degree at most $5$, as in Theorem~\ref{thm:main}, the last step is not needed (Remark~\ref{rem:shortcut}).

\subsection{Relation to the work of Liu and of Hao, Luo and M\'a\v{c}ajov\'a}\label{subsec:attribution}
Hao, Luo and M\'a\v{c}ajov\'a~\cite[Sections~2--3]{hao-2026-quasi-bisections-subcubic} work with subcubic graphs and capacity $1$. They use descents, which end at admissible colourings. Their Lemma~3.1 is the case of our charge bound (Lemma~\ref{lem:interval}) for that capacity, with an arbitrary set of deleted edges in place of a minimum one. Liu~\cite[Section~3.1]{liu-2026-exact-bisections} works with bridgeless cubic graphs and capacity $1$, for the exact form of the Ban--Linial conjecture. He gives the sides by the sign of the charge, which in our language is a gap at $0$. In that setting he defines mixed colourings and the least cost $m$ of a mixed colouring~\cite[(5)]{liu-2026-exact-bisections}, and states the ``raw-walk barrier'': no walk of colourings of cost below $m$ joins sinks of opposite sides. These are our Lemma~\ref{lem:meet} restricted to colourings, the level $m$, and Lemma~\ref{lem:barrier}. In the proof of~\cite[Lemma~3.1]{liu-2026-exact-bisections} he lets two first descents of a mixed colouring of cost $m$ commute, which gives a common descendant below $m$. Our Lemma~\ref{lem:nomixed} uses the same commutation. Our paper~\cite{solganik-2026-linear-forest-bisections} on isomorphic linear-forest bisections of cubic graphs works in the same setting of cubic graphs, capacity~$1$ and descents; it also takes a mixed colouring of least energy and analyses its first descents in the same way, and it compares this part with Liu's work in detail. In Liu's setting~(H1) fails, since $2\cdot1<3$, so there are no lateral flips, and the least mixing happens at a colouring. Liu then analyses a four-vertex star at that colouring (the ``least fork'') and strips of pentagons with computer assistance. We use none of this. The following is new here: lateral pairs and their levels; sides for an arbitrary gap $q_0$; the exclusion of mixed colourings at level $m$ under~(H1) (Lemma~\ref{lem:nomixed}); the structure of the pivot pair (Lemma~\ref{lem:pivot}); the four-flip walk (Lemma~\ref{lem:sink}); the sink end on top (Lemma~\ref{lem:top}); the charge bound for general capacities under~(H2); the window (Lemma~\ref{lem:window}); the energy for colour-dependent capacities; and the pivot exchange (Lemma~\ref{lem:exchange}).

\subsection{Sides, the least level and the barrier}\label{subsec:sides}
In this subsection and the next only~(H1) is used. Fix any assignment of a \emph{side} $+$ or $-$ to each sink in which both sides occur. For a colouring $\sigma$ let $R(\sigma)$ be the set of sides of the sinks reachable from $\sigma$ by finite sequences of descents; the empty sequence counts.
\begin{enumerate}
\item[(R1)] $R(\sigma)\ne\emptyset$ for every $\sigma$, by Observation~\ref{obs:basic}(a).
\item[(R2)] If $\sigma\to\sigma^u$ is a descent, then $R(\sigma^u)\subseteq R(\sigma)$.
\item[(R3)] If $\sigma$ is not a sink, then $R(\sigma)$ is the union of the sets $R(\sigma^u)$ over the eligible vertices $u$ of $\sigma$.
\item[(R4)] If $\tau$ is a sink, then $R(\tau)=\{\mathrm{side}(\tau)\}$.
\end{enumerate}
By (R1) and (R2), if $R(\sigma)$ is a singleton and $\sigma\to\sigma^u$ is a descent, then $R(\sigma^u)=R(\sigma)$. A colouring $\sigma$ is \emph{mixed} if $R(\sigma)=\{+,-\}$, and a lateral pair $\{\sigma,\sigma^v\}$ is \emph{mixed} if $R(\sigma)\cup R(\sigma^v)=\{+,-\}$.

\begin{lemma}[a meeting point exists]\label{lem:meet}
Some colouring is mixed, or some lateral pair is mixed.
\end{lemma}

\begin{proof}
If no colouring is mixed, every set $R(\sigma)$ is a singleton by (R1). Choose sinks $\tau_+$ and $\tau_-$ of sides $+$ and $-$, and pass from $\tau_+$ to $\tau_-$ by flipping, one at a time, the vertices at which they differ. Some consecutive pair $\sigma,\sigma^x$ has $R(\sigma)\ne R(\sigma^x)$. If $x$ is eligible in $\sigma$ or in $\sigma^x$, then one of the two singletons contains the other by (R2), so they are equal. Hence, by Observation~\ref{obs:basic}(e), $\{\sigma,\sigma^x\}$ is a lateral pair, and it is mixed.
\end{proof}

By Lemma~\ref{lem:meet} the following minimum is taken over a non-empty finite set:
\[
m:=\min\left(\{\En(\sigma):\ \sigma\text{ is mixed}\}\cup\{\lambda(P):\ P\text{ is a mixed lateral pair}\}\right).
\]
A colouring of energy less than $m$ is not mixed, and a lateral pair of level less than $m$ is not mixed.

\begin{lemma}[barrier]\label{lem:barrier}
If $\En(\sigma)<m$ and $\En(\sigma^x)<m$, then $R(\sigma)=R(\sigma^x)$, and this set is a singleton. Consequently, $R$ is constant along every walk of single flips all of whose colourings have energy less than $m$.
\end{lemma}

\begin{proof}
Neither colouring is mixed, so by (R1) both sets are singletons. If $x$ is eligible in $\sigma$ or in $\sigma^x$, they are equal by (R2). Otherwise $\{\sigma,\sigma^x\}$ is a lateral pair of level less than $m$, so it is not mixed, and again the two singletons are equal. The second statement follows by induction along the walk.
\end{proof}

\begin{lemma}[no mixed colouring at level $m$]\label{lem:nomixed}
No mixed colouring has energy $m$.
\end{lemma}

\begin{proof}
Let $\sigma$ be mixed with $\En(\sigma)=m$. By (R4) it is not a sink, and by (R3) there are eligible vertices $u$ and $w$ with $+\in R(\sigma^u)$ and $-\in R(\sigma^w)$. By~(D), $\En(\sigma^u)\le m-2$ and $\En(\sigma^w)\le m-2$, so neither is mixed: $R(\sigma^u)=\{+\}$ and $R(\sigma^w)=\{-\}$. In particular $u\ne w$. By Lemma~\ref{lem:flip}(b),(c) and~\eqref{eq:active}, $\ell_{\sigma^u}(w)\ge\ell_\sigma(w)-1\ge\kappa_\sigma(w)=\kappa_{\sigma^u}(w)$, so $\En(\sigma^{uw})\le\En(\sigma^u)\le m-2$ by~(N). The walk $\sigma^u\to\sigma^{uw}\to\sigma^w$, whose second step flips $u$ back, lies below level $m$ and joins $R=\{+\}$ to $R=\{-\}$, contrary to Lemma~\ref{lem:barrier}.
\end{proof}

\subsection{The pivot pairs}\label{subsec:pivot}
Let $\cP$ be the set of mixed lateral pairs of level exactly $m$. By Lemmas~\ref{lem:meet} and~\ref{lem:nomixed}, $\cP\ne\emptyset$. For an end $\rho$ of a pair with pivot $p$ we write $\bar\rho=\rho^p$ for the other end, and $L_\rho$ for the set of neighbours $w$ of $p$ with $\rho(w)=\rho(p)$; so $|L_\rho|=\ell_\rho(p)$, and $L_{\bar\rho}$ is the set of the other neighbours of $p$.

\begin{lemma}[pivot structure]\label{lem:pivot}
Let $P\in\cP$, with pivot $p$.
\begin{enumerate}
\item[(a)] Both ends of $P$ have energy at most $m$, and their sets $R$ are distinct singletons.
\item[(b)] No vertex is eligible in both ends of $P$. If $\rho$ is an end of $P$ and $u$ is eligible in $\rho$, then $u\ne p$, $u\in L_\rho$, $\ell_\rho(u)=\kappa_\rho(u)+1$ and $\ell_{\bar\rho}(u)=\kappa_\rho(u)=\kappa_{\bar\rho}(u)$.
\end{enumerate}
\end{lemma}

\begin{proof}
(a) Each end has energy at most the level $m$. An end of energy less than $m$ is not mixed by the definition of $m$, and an end of energy $m$ is not mixed by Lemma~\ref{lem:nomixed}. So both sets $R$ are singletons by~(R1), and their union is $\{+,-\}$.

(b) Let $P=\{\sigma,\sigma'\}$ with $\sigma'=\sigma^p$, and suppose that $u$ is eligible in both ends. Then $u\ne p$, because $P$ is lateral. By~(D) and~(a), $\En(\sigma^u)\le m-2$ and $\En(\sigma'^u)\le m-2$, and $R(\sigma^u)=R(\sigma)$, $R(\sigma'^u)=R(\sigma')$. But $\sigma'^u=(\sigma^u)^p$, so Lemma~\ref{lem:barrier} gives $R(\sigma)=R(\sigma')$, contrary to~(a).

Now let $u$ be eligible in $\rho$. Then $u\ne p$, and $u$ is not eligible in $\bar\rho$, so $\ell_{\bar\rho}(u)\le\kappa_{\bar\rho}(u)=\kappa_\rho(u)<\ell_\rho(u)$ by~\eqref{eq:active}. By Lemma~\ref{lem:flip}(b),(c), under the flip $\rho\to\rho^p$ the like-degree of $u\ne p$ decreases only if $u\in L_\rho$, and then by exactly $1$. So $u\in L_\rho$ and $\ell_\rho(u)=\ell_{\bar\rho}(u)+1\le\kappa_\rho(u)+1$, hence $\ell_\rho(u)=\kappa_\rho(u)+1$ and $\ell_{\bar\rho}(u)=\kappa_\rho(u)$.
\end{proof}

\begin{lemma}[one end is a sink]\label{lem:sink}
Every $P\in\cP$ has an end that is a sink.
\end{lemma}

\begin{proof}
Let $P=\{\sigma,\sigma'\}$ with pivot $p$, and suppose that $a$ is eligible in $\sigma$ and $c$ is eligible in $\sigma'$. By Lemma~\ref{lem:pivot}(b), $\sigma(a)=\sigma(p)$ and $\sigma(c)=\sigma'(c)=\sigma'(p)=-\sigma(p)$; so $a$, $c$, $p$ are distinct, $a$ and $c$ are neighbours of $p$, and $\ell_\sigma(c)=\kappa_\sigma(c)$. Consider the walk
\[
W_0=\sigma^a\ \to\ W_1=W_0^c\ \to\ W_2=W_1^p\ \to\ W_3=W_2^a=\sigma'^c .
\]
\begin{itemize}
\item $\En(W_0)=\En(\sigma)-D$ with $D\ge2$, by~(D); so $\En(W_0)\le m-2$.
\item $W_0\to W_1$. If $a\not\sim c$, then $\ell_{W_0}(c)=\ell_\sigma(c)$. If $a\sim c$, then $\sigma(a)\ne\sigma(c)$ and $\ell_{W_0}(c)=\ell_\sigma(c)+1$. In both cases $\ell_{W_0}(c)\ge\kappa_\sigma(c)=\kappa_{W_0}(c)$, so $\En(W_1)\le\En(W_0)$ by~(N).
\item $W_1\to W_2$. In $W_1$ the vertex $p$ has colour $\sigma(p)$; its neighbour $a$ was like and is now unlike, its neighbour $c$ was unlike and is now like, and its other neighbours are unchanged. So $\ell_{W_1}(p)=\ell_\sigma(p)$, and Lemma~\ref{lem:eflip} gives $\En(W_2)-\En(W_1)=\En(\sigma')-\En(\sigma)$. Hence $\En(W_2)\le\En(\sigma')-D\le m-2$.
\item $\En(W_3)\le\En(\sigma')-2\le m-2$, by~(D).
\end{itemize}
By Lemma~\ref{lem:barrier}, $R(W_0)=R(W_3)$. But $R(W_0)=R(\sigma)$ and $R(W_3)=R(\sigma')$, since both are reached by a descent from an end whose set $R$ is a singleton. This contradicts Lemma~\ref{lem:pivot}(a).
\end{proof}

\begin{lemma}[the sink end is on top]\label{lem:top}
Let $P\in\cP$ with pivot $p$, let $\tau_1$ be an end of $P$ that is not a sink, and let $\tau_0=\tau_1^p$. Then $\En(\tau_0)=m\ge\En(\tau_1)$ and $\ell_{\tau_1}(p)\le t_{\tau_1}(p)$.
\end{lemma}

\begin{proof}
Suppose that $\En(\tau_0)<m$. Let $a$ be eligible in $\tau_1$; then $a\ne p$. By Lemma~\ref{lem:flip}(b),(c) and~\eqref{eq:active}, $\ell_{\tau_0}(a)\ge\ell_{\tau_1}(a)-1\ge\kappa_{\tau_1}(a)=\kappa_{\tau_0}(a)$, so $\En(\tau_0^a)\le\En(\tau_0)<m$ by~(N). Also $\En(\tau_1^a)\le m-2$ by~(D), and $\tau_1^a=(\tau_0^a)^p$. By Lemma~\ref{lem:barrier} applied to the walk $\tau_0\to\tau_0^a\to\tau_1^a$, and since $R(\tau_1^a)=R(\tau_1)$, we get $R(\tau_0)=R(\tau_1)$, contrary to Lemma~\ref{lem:pivot}(a). So $\En(\tau_0)=m\ge\En(\tau_1)$, and Lemma~\ref{lem:eflip} gives $0\le\En(\tau_0)-\En(\tau_1)=2(t_{\tau_1}(p)-\ell_{\tau_1}(p))$.
\end{proof}

Lemmas~\ref{lem:meet}--\ref{lem:top} use only (R1)--(R4), Lemmas~\ref{lem:flip} and~\ref{lem:eflip}, and~(H1) (through~(T1), (D), (N) and Observation~\ref{obs:basic}(e)). They hold for every simple graph, of any maximum degree, every pair of integer capacities satisfying~(H1), and every assignment of sides in which both sides occur. Lemma~\ref{lem:top} depends on the minimality of $m$; its content lies at pivots where a lateral flip changes the energy, for instance at pivots of odd degree under the Bollob\'as--Scott capacity, where it excludes $\ell_{\tau_1}(p)=3$ at degree $5$.

\subsection{Charges along descents}\label{subsec:interval}
For a colouring $\tau$ and a colour $X$, let $G_X(\tau)$ be the subgraph induced by the vertices of colour $X$; the degree of a vertex in it is its like-degree. If $\kappa_X\ge0$, let the \emph{excess} $r_X(\tau)$ be the least number of edges of $G_X(\tau)$ whose deletion leaves every vertex $y$ with degree at most $\kappa_X(y)$. So $\tau$ is a sink if and only if $r_+(\tau)=r_-(\tau)=0$.

\begin{lemma}[charge bound]\label{lem:interval}
Let $\kappa_\pm$ satisfy~\textup{(H1)} and~\textup{(H2)}. For every colouring $\tau$, every sink $\tau^*$ reachable from $\tau$ by descents satisfies
\[
\#_+(\tau)-r_+(\tau)\ \le\ \#_+(\tau^*)\ \le\ \#_+(\tau)+r_-(\tau),
\]
that is, $Q(\tau^*)\in\bigl[Q(\tau)-2r_+(\tau),\,Q(\tau)+2r_-(\tau)\bigr]$.
\end{lemma}

\begin{proof}
Let $x$ be eligible in $\tau$, let $X$ be its colour, and put $\tilde\tau=\tau^x$.
\begin{itemize}
\item \emph{$r_X$ drops by at least $1$.} Let $F$ be a set of $r_X(\tau)$ edges of $G_X(\tau)$ whose deletion leaves every degree at most the capacity. Since $x$ has degree $\ell_\tau(x)\ge\kappa_X(x)+1$ in $G_X(\tau)$, $F$ contains an edge at $x$. Now $G_X(\tilde\tau)=G_X(\tau)-x$, and with $F'$ the set of edges of $F$ not at $x$, $G_X(\tilde\tau)-F'=(G_X(\tau)-F)-x$. So $r_X(\tilde\tau)\le r_X(\tau)-1$.
\item \emph{$r_{-X}$ grows by at most $1$.} The graph $G_{-X}(\tilde\tau)$ is $G_{-X}(\tau)$ together with $x$ and the set $E_x$ of edges from $x$ to its neighbours of colour $-X$. By~(H2), $|E_x|=d(x)-\ell_\tau(x)\le d(x)-\kappa_X(x)-1\le1$. If $F$ is optimal for $G_{-X}(\tau)$, then $G_{-X}(\tilde\tau)-(F\cup E_x)$ is $G_{-X}(\tau)-F$ together with the isolated vertex $x$, whose degree $0$ is at most $\kappa_{-X}(x)$ by~(H2). So $r_{-X}(\tilde\tau)\le r_{-X}(\tau)+1$.
\item \emph{$\#_+$ changes by exactly $1$}: by $-1$ if $X=+$, and by $+1$ if $X=-$.
\end{itemize}
Hence $\varphi=\#_+-r_+$ does not decrease and $\psi=\#_++r_-$ does not increase along descents. At a sink both excesses vanish, so $\varphi(\tau)\le\#_+(\tau^*)\le\psi(\tau)$.
\end{proof}

This is the only use of~(H2) besides Step~1 of Lemma~\ref{lem:exchange}. Under the external rule $\kappa_\pm=\lfloor d/2\rfloor$, which violates~(H1) at odd degree, the descent lemmas fail: $K_{1,3}$ and the Petersen graph have $\cA=\{-2,2\}$ (Remark~\ref{rem:sharp}).

\subsection{End of the proof}\label{subsec:end}
Now let~(H1) and~(H2) hold, and suppose, for a contradiction, that some $q_0\equiv n\pmod2$ with $\min\cA<q_0<\max\cA$ is not in $\cA$. Give every sink $\tau$ the side $+$ if $Q(\tau)>q_0$ and $-$ if $Q(\tau)<q_0$. Both sides occur, and two sinks of opposite sides have charges differing by at least $4$. Sections~\ref{subsec:sides} and~\ref{subsec:pivot} apply.

\begin{lemma}[two sink ends]\label{lem:twosinks}
No pair of $\cP$ has two ends that are sinks.
\end{lemma}

\begin{proof}
If both ends $\tau$, $\tau^p$ are sinks, their sides differ by~(R4) and Lemma~\ref{lem:pivot}(a), so their charges differ by at least $4$; but they differ by $2$.
\end{proof}

So every $P\in\cP$ has exactly one sink end $\tau_0(P)$; let $\tau_1(P)$ be the other end and put $\mu(P)=\ell_{\tau_1(P)}(p)=|L_{\tau_1(P)}|$, where $p$ is the pivot.

\begin{lemma}[window]\label{lem:window}
Let $P\in\cP$, and let $Y$ be the set of vertices eligible in $\tau_1(P)$. Then $|Y|\ge3$, and in particular $\mu(P)\ge3$.
\end{lemma}

\begin{proof}
Let $v$ be the pivot, $\tau_0=\tau_0(P)$, $\tau_1=\tau_1(P)=\tau_0^v$, $\eps=\tau_1(v)$ and $s=\mathrm{side}(\tau_0)$. Then $R(\tau_0)=\{s\}$ and $R(\tau_1)=\{-s\}$.
\begin{enumerate}
\item By Lemma~\ref{lem:pivot}(b) with $\rho=\tau_1$, every $y\in Y$ is a neighbour of $v$ of colour $\eps$ with $\ell_{\tau_1}(y)=\kappa_\eps(y)+1$; so $Y\subseteq L_{\tau_1}$ and $\mu(P)\ge|Y|$.
\end{enumerate}
Suppose now that $|Y|\le2$.
\begin{enumerate}
\setcounter{enumi}{1}
\item Every vertex of colour $-\eps$ lies outside $Y$, so $r_{-\eps}(\tau_1)=0$.
\item Let $F=\{vy:\ y\in Y\}$, a set of $|Y|$ edges of $G_\eps(\tau_1)$. In $G_\eps(\tau_1)-F$ each $y\in Y$ has degree $\kappa_\eps(y)$; $v$ has degree $\ell_{\tau_1}(v)-|Y|\le\kappa_\eps(v)$, since $v$ is not eligible in $\tau_1$; and every other vertex of colour $\eps$ keeps its degree $\ell_{\tau_1}(w)\le\kappa_\eps(w)$. So $r_\eps(\tau_1)\le|Y|\le2$.
\item Let $\tau^*$ be a sink reachable from $\tau_1$. Since $\#_+(\tau_1)=\#_+(\tau_0)+\eps$, Lemma~\ref{lem:interval} and items~2--3 give $|\#_+(\tau^*)-\#_+(\tau_0)|\le1$, so $|Q(\tau^*)-Q(\tau_0)|\le2$.
\item But $\mathrm{side}(\tau^*)\in R(\tau_1)=\{-s\}$, so $|Q(\tau^*)-Q(\tau_0)|\ge4$, a contradiction.\qedhere
\end{enumerate}
\end{proof}

\begin{remark}[pivots of degree at most five]\label{rem:shortcut}
If the pivot $v$ of some $P\in\cP$ has degree at most $5$, then Lemma~\ref{lem:top}, applied with the non-sink end $\tau_1$, and~(T2) give $|Y|\le\mu(P)=\ell_{\tau_1}(v)\le\lfloor t_\eps(v)\rfloor\le2$, contrary to Lemma~\ref{lem:window}. So for graphs of maximum degree at most $5$ the proof ends here, and Lemma~\ref{lem:exchange} is not needed. At a pivot of degree $6$ with $\kappa_\pm=4$ this bound is only $3$.
\end{remark}

\begin{lemma}[pivot exchange]\label{lem:exchange}
Let $P\in\cP$ with pivot $v$, put $\tau_0=\tau_0(P)$ and $\tau_1=\tau_1(P)=\tau_0^v$, and let $y$ be eligible in $\tau_1$. Then $P'=\{\tau_0^y,\tau_1^y\}$ lies in $\cP$, its pivot is $v$, $\tau_0(P')=\tau_0^y$, and $\mu(P')=\mu(P)-1$.
\end{lemma}

\begin{proof}
Put $\eps=\tau_1(v)$ and $s=\mathrm{side}(\tau_0)$.

\emph{Step 0.} By Lemma~\ref{lem:pivot}(b), $y\ne v$, $y\sim v$, $\tau_1(y)=\tau_0(y)=\eps$, and $\ell_{\tau_0}(y)=\kappa_\eps(y)$. Also $R(\tau_0)=\{s\}$ and $R(\tau_1)=\{-s\}$.

\emph{Step 1.} $\ell_{\tau_0^y}(y)=d(y)-\kappa_\eps(y)$, which is at most $\kappa_{-\eps}(y)$ by~(H1) and at most $2$ by~(H2).

\emph{Step 2.} By~(N) and Lemma~\ref{lem:pivot}(a), $\En(\tau_0^y)\le\En(\tau_0)\le m$.

\emph{Step 3.} By~(D), $\En(\tau_1^y)\le m-2$, and $R(\tau_1^y)=\{-s\}$.

\emph{Step 4.} $\tau_1^y=(\tau_0^y)^v$, so $\tau_0^y$ and $\tau_1^y$ differ exactly at $v$.

\emph{Case (a): $-s\in R(\tau_0^y)$.} The vertex $y$ is not eligible in the sink $\tau_0$, nor in $\tau_0^y$ by Step~1. So $P_a=\{\tau_0,\tau_0^y\}$ is a lateral pair with pivot $y$; it is mixed, and its level is at most $m$ by Step~2, hence exactly $m$, so $P_a\in\cP$. Its sink end is $\tau_0$, so $\tau_1(P_a)=\tau_0^y$ and $\mu(P_a)=\ell_{\tau_0^y}(y)\le2$ by Step~1, whatever the degree of $y$. This contradicts Lemma~\ref{lem:window}.

\emph{Case (b): $R(\tau_0^y)=\{s\}$.} If $v$ were eligible in $\tau_0^y$ or in $\tau_1^y$, then~(R2) would give $\{-s\}\subseteq\{s\}$ or $\{s\}\subseteq\{-s\}$. So $P'$ is a lateral pair with pivot $v$; it is mixed, and its level is at most $m$ by Steps~2 and~3, hence $P'\in\cP$. If its sink end were $\tau_1^y$, Lemma~\ref{lem:top} would give $\En(\tau_1^y)=m$, contrary to Step~3. So $\tau_0(P')=\tau_0^y$ and $\tau_1(P')=\tau_1^y$. Finally $y\in L_{\tau_1}$, so flipping $y$ at $\tau_1$ lowers the like-degree of $v$ by one: $\mu(P')=\mu(P)-1$.
\end{proof}

\begin{proof}[End of the proof of Theorem~\ref{thm:colour}]
Choose $P\in\cP$ with $\mu(P)$ as small as possible. The end $\tau_1(P)$ is not a sink, so some $y$ is eligible in it, and Lemma~\ref{lem:exchange} gives $P'\in\cP$ with $\mu(P')<\mu(P)$, a contradiction. So $\cA$ has no gap; it is non-empty by Observation~\ref{obs:basic}(b), and all its elements have the parity of $n$.
\end{proof}

\begin{remark}[where the hypotheses are used]\label{rem:hyp}
\emph{Simplicity}: in Lemma~\ref{lem:flip}(b) and in item~3 of Lemma~\ref{lem:window} (distinct edges $vy$). \emph{(H1)}: in~(T1), hence in~(D), (N) and all of Sections~\ref{subsec:sides}--\ref{subsec:pivot}, and in Step~1 of Lemma~\ref{lem:exchange}. \emph{(H2)}: only in Lemma~\ref{lem:interval} and in Step~1 of Lemma~\ref{lem:exchange}, never at the pivot of a given pair; this is why no bound on the degrees is needed. \emph{The gap}: only in Section~\ref{subsec:end}. Connectivity, regularity and the symmetry $\cA=-\cA$ are not used.
\end{remark}

\begin{example}[the proof on $C_8^2$]\label{ex:worked}
Take the colourings $\tau$, $\tau^1$, $\rho$ of Example~\ref{ex:C8}, and give $\tau$ the side $+$, $\rho$ the side $-$, and the other sinks arbitrary sides (Section~\ref{subsec:sides} allows this). Then $\{\tau,\tau^1\}$ is a mixed neutral pair of level $6$ with pivot $1$, $L_\tau=\{0,3\}$, $L_{\tau^1}=\{2,7\}$, and the only eligible vertex of $\tau^1$ is $7\in L_{\tau^1}$, with like-degree $3=\kappa(7)+1$, as Lemma~\ref{lem:pivot}(b) predicts. The class $+$ of $\tau^1$ is $\{0,3,4\}$ and spans one edge, so $r_+(\tau^1)=0$; the class $-$ spans $12,17,56,57,67$, and deleting $17$ leaves maximum degree $2$, so $r_-(\tau^1)=1$. Lemma~\ref{lem:interval} confines the sinks reachable from $\tau^1$ to charges in $[-2,0]$, and indeed $Q(\rho)=0$. Had $\tau$ been a sink just above a gap at $-2$, this pair could not have been mixed.
\end{example}

\section{Theorem~\ref{thm:main} and the bisection statements}\label{sec:consequences}

\subsection{Proof of Theorem~\ref{thm:main} and Corollary~\ref{cor:weak}}\label{subsec:mainproof}
Let $\kappa$ be integer-valued with $\kappa(v)\ge\lceil d(v)/2\rceil$, and put $\kappa_+=\kappa_-=\kappa$. Then~(H1) holds, and~(H2) holds at every vertex of degree at most $5$, since $\kappa\ge\lceil d/2\rceil\ge d-2$ for $d\le5$. So Theorem~\ref{thm:colour} shows: \emph{for every graph of maximum degree at most $5$ and every integer-valued $\kappa\ge\lceil d/2\rceil$, the charges of the colourings with $\ell_\sigma\le\kappa$ form a non-empty parity interval.} The case $\kappa=\lceil d/2\rceil$ is Theorem~\ref{thm:main}. By Remark~\ref{rem:shortcut}, this case needs only Sections~\ref{subsec:sides}--\ref{subsec:end} up to Lemma~\ref{lem:window}, with the cost in place of the energy.

\begin{proof}[Proof of Corollary~\ref{cor:weak}]
Let $q^*\in\{0,1\}$ with $q^*\equiv n\pmod 2$. By Observation~\ref{obs:basic}(b),(d), $\cA(G)$ is non-empty and symmetric, so $\max\cA(G)\ge q^*$ and $\min\cA(G)\le-q^*$, and Theorem~\ref{thm:main} gives $q^*\in\cA(G)$. A weakly external colouring of charge $q^*$ is a bisection. If every degree is even, then $\lceil d/2\rceil=\lfloor d/2\rfloor$, so it is external.
\end{proof}

\begin{corollary}\label{cor:bisection}
Every $4$-regular graph on $n$ vertices has an external bisection, that is, a partition into classes of sizes $\lfloor n/2\rfloor$ and $\lceil n/2\rceil$ in which every vertex has at least two of its four neighbours in the other class. Moreover, the charges of the external colourings of a $4$-regular graph form a parity interval.
\end{corollary}

\begin{corollary}\label{cor:five}
Every $5$-regular graph on $n$ vertices has a bisection in which every vertex has at least two of its five neighbours in the other class. Moreover, the charges of the colourings of a $5$-regular graph in which every vertex has at most three like neighbours form a parity interval.
\end{corollary}

\begin{proof}[Proof of Corollaries~\ref{cor:bisection} and~\ref{cor:five}]
For $d=4$ the weakly external colourings are the external ones, with at most two like neighbours; for $d=5$ they are those with at most three like neighbours, that is, at least two unlike ones. Apply Theorem~\ref{thm:main} and Corollary~\ref{cor:weak}.
\end{proof}

For a $4$-regular graph the conjecture asks for at least $3/2$, that is two, external neighbours, so Corollary~\ref{cor:bisection} is exactly its $4$-regular case, including odd $n$. No connectivity or edge-colouring hypothesis is needed. In particular every $4$-regular graph of odd order is covered; such a graph is of class~$2$. By symmetry, Theorem~\ref{thm:main} also gives a weakly external partition whose class sizes differ by exactly $j$, for every $j\equiv n\pmod2$ with $0\le j\le\max\cA(G)$.

\subsection{Context}\label{subsec:context}
Ban and Linial prove~\cite[Theorem~4]{ban-2013-internal-partitions} that ``every class-1 3- or 4-regular graph $G$ has an external bisection.'' Yan and Chen~\cite{yan-2024-weak-external-bisections} obtain weakly external bisections of $k$-regular graphs under an upper bound on the maximum bisection size~\cite[Theorem~1.1]{yan-2024-weak-external-bisections}, and external bisections of $4$-regular graphs with a $2$-factor of special kinds or with a hamiltonian cycle~\cite[Theorem~1.3, Corollaries~1.1 and~1.2]{yan-2024-weak-external-bisections}, with analogues for $5$-regular graphs. For degree at most $5$ Corollaries~\ref{cor:weak}--\ref{cor:five} contain these results without any of their conditions; only for $k\ge6$ does~\cite[Theorem~1.1]{yan-2024-weak-external-bisections} go beyond ours. Y.~Liu~\cite[Theorems~1.1--1.3]{liu-2024-weak-external-bisection} proves the conjecture for some bipartite graphs, crown graphs and windmill graphs. For cubic graphs the existence part of Corollary~\ref{cor:weak} follows from~\cite[Theorem~11]{esperet-2017-flows-bisections}: every cubic graph has a $5$-weak bisection, in which every vertex has at most $2$ neighbours in its own class. For cubic graphs, therefore, what Theorem~\ref{thm:main} adds is the interval property. The nearest interval-type result we know concerns capacity $1$. The $2$-quasi-bisection conjecture of Ban and Linial~\cite[Conjecture~3]{ban-2016-internal-partitions} (see also~\cite{esperet-2017-flows-bisections}; DeVos and Nurse~\cite{devos-2025-ban-linial-conjecture} proved it for two special classes of cubic graphs) was proved for cubic graphs by two of the present authors~\cite{mamleev-2026-cubic-quasi-bisection}, with a Lean formalisation. A later, independent proof for all subcubic graphs is due to Hao, Luo and M\'a\v{c}ajov\'a~\cite[Theorem~2.1, Corollary~2.2]{hao-2026-quasi-bisections-subcubic}, who show that the class sizes of the colourings with at most one like neighbour per vertex have gaps of at most $2$. Under that rule gaps do occur: the Petersen graph has external partitions with classes of sizes $4$ and $6$ but no external bisection~\cite{ban-2016-internal-partitions}.

\subsection{Bisections for colour-dependent capacities}\label{subsec:bisections}

\begin{corollary}\label{cor:orient}
Let $G$ be a simple graph on $n$ vertices, of any maximum degree, and let $\kappa_\pm$ satisfy~\textup{(H1)} and~\textup{(H2)}, with $\kappa_\pm\ge\lfloor d/2\rfloor$ at every vertex. Then $G$ has admissible colourings with exactly $\lceil n/2\rceil$ and with exactly $\lfloor n/2\rfloor$ vertices of colour $+$.
\end{corollary}

\begin{proof}
By Observation~\ref{obs:basic}(c) a maximum cut $\sigma$ and $-\sigma$ are admissible, so $\pm Q(\sigma)\in\cA$. If $|Q(\sigma)|\le1$ these are the two charges $\pm(n\bmod2)$; otherwise Theorem~\ref{thm:colour} gives every $q\equiv n\pmod2$ with $|q|\le|Q(\sigma)|$. Admissible colourings of charge $n\bmod 2$ and $-(n\bmod2)$ have $\lceil n/2\rceil$ and $\lfloor n/2\rfloor$ vertices of colour $+$.
\end{proof}

Put $\kappa^*(v)=\max\{\lceil d(v)/2\rceil,\ d(v)-2\}$.

\begin{corollary}\label{cor:kstar}
Let $G$ be a simple graph on $n$ vertices, of any maximum degree.
\begin{enumerate}
\item[(a)] The charges of the colourings in which every vertex $v$ has at most $\kappa^*(v)$ like neighbours form a non-empty parity interval that is symmetric about $0$.
\item[(b)] $G$ has a bisection in which every vertex $v$ has at most $\kappa^*(v)$ neighbours in its own class; equivalently, at least $\min\{\lfloor d(v)/2\rfloor,2\}$ in the other class.
\item[(c)] $\kappa^*$ is the pointwise least integer-valued $\kappa$ such that $\kappa_+=\kappa_-=\kappa$ satisfies~\textup{(H1)} and~\textup{(H2)}, and $\kappa^*(v)=\lceil d(v)/2\rceil$ if and only if $d(v)\le5$.
\end{enumerate}
\end{corollary}

\begin{proof}
(a) $\kappa_\pm=\kappa^*$ satisfies~(H1), since $2\kappa^*\ge d$, and~(H2), since $\kappa^*\ge\max\{0,d-2\}$; symmetry is Observation~\ref{obs:basic}(d). (b) Apply Corollary~\ref{cor:orient}, and note $d-\kappa^*=\min\{\lfloor d/2\rfloor,2\}$. (c) For $\kappa_+=\kappa_-=\kappa$, (H1) means $\kappa\ge\lceil d/2\rceil$ and~(H2) means $\kappa\ge\max\{0,d-2\}$; and $\lceil d/2\rceil\ge d-2$ if and only if $\lfloor d/2\rfloor\le2$, that is, $d\le5$.
\end{proof}

Part~(b) is a weak statement; we state it as a consequence of Theorem~\ref{thm:colour}, not as new. Part~(c) is consistent with the threshold $6$ of Proposition~\ref{prop:deg6}: the Bollob\'as--Scott capacity meets~(H2) exactly at the vertices of degree at most $5$, and at degree $6$ it lies one unit below it.

\begin{remark}[the hypotheses are needed]\label{rem:sharp}
(i) \emph{(H1).} For $K_3$ with $\kappa_\pm\equiv0$, which satisfies~(H2), no colouring is admissible. With $\kappa_\pm=\lfloor d/2\rfloor$, which satisfies~(H2) but violates~(H1) at odd degree, $\cA(K_{1,3})=\{-2,2\}$ (every leaf must avoid the colour of the centre), and $\cA$ of the Petersen graph is $\{-2,2\}$~\cite{ban-2016-internal-partitions}.

(ii) \emph{(H2) cannot be weakened by one unit at a single vertex.} For $d\ge3$, give the leaves of $K_{1,d}$ the capacities $(\kappa_+,\kappa_-)=(0,1)$ and the centre $(d,d-3)$. Then~(H1) holds everywhere and~(H2) fails only at the centre, by one unit. If the centre has colour $+$, every leaf has colour $-$, and the charge is $-(d-1)$. If it has colour $-$, every leaf is admissible in either colour and the centre needs $j\le d-3$, where $j$ is the number of leaves of colour $-$; the charges are $d-1-2j$. So $\cA=\{-(d-1)\}\cup\{-(d-5),\dots,d-1\}$, which misses $-(d-3)$. With $(d,d-2)$ at the centre, $j=d-2$ is allowed and $\cA$ is a parity interval.

(iii) \emph{Maximum degree $6$.} With $\kappa_\pm=\lceil d/2\rceil$, both $K_{2,6}$, with $\cA=\{-4,0,4\}$ (Proposition~\ref{prop:N1}), and $\Gsix$, with a gap at $0$ (Proposition~\ref{prop:deg6}), satisfy~(H1) everywhere and violate~(H2) only at their vertices of degree $6$, by one unit. So does the $6$-regular graph $\Theta_{20}$, with $\cA=\{-4,0,4\}$ (Proposition~\ref{prop:theta}), at every vertex.
\end{remark}

Call a class $A$ of a partition \emph{external} if every $v\in A$ has at most $\lfloor d(v)/2\rfloor$ neighbours in $A$, and \emph{weakly external} if every $v\in A$ has at most $\lceil d(v)/2\rceil$.

\begin{corollary}\label{cor:halfext}
Let $G$ be a simple graph of maximum degree at most $4$ on $n$ vertices. Then $G$ has a bisection $(A,B)$ in which $A$ is external and $B$ is weakly external; if $n$ is odd, there is one with $|A|=\lceil n/2\rceil$ and one with $|A|=\lfloor n/2\rfloor$. In particular, every subcubic graph has a bisection $(A,B)$ with $\Delta(G[A])\le1$ and $\Delta(G[B])\le2$.
\end{corollary}

\begin{proof}
Take $\kappa_+=\lfloor d/2\rfloor$ and $\kappa_-=\lceil d/2\rceil$. Then~(H1) holds with equality, and for $d\le4$, $\lfloor d/2\rfloor\ge\max\{0,d-2\}$ (the values are $0,0,1,1,2$ and $0,0,0,1,2$), so~(H2) holds. Apply Corollary~\ref{cor:orient}, with $A$ the class of colour $+$. For subcubic graphs $\lfloor d/2\rfloor\le1$ and $\lceil d/2\rceil\le2$.
\end{proof}

For subcubic graphs this strengthens Corollary~\ref{cor:weak} on one side; both classes cannot be external, by the Petersen graph, and the bound $\Delta(G[A])\le1$ is not part of~\cite[Theorem~11]{esperet-2017-flows-bisections}. For maximum degree $5$ the same argument, with $\kappa_+=3$ at the vertices of degree $5$, gives a bisection in which $B$ is weakly external and every vertex $v$ of $A$ has at most $\lfloor d(v)/2\rfloor$ neighbours in $A$ if $d(v)\le4$, and at most $3$ if $d(v)=5$.

\begin{proof}[Proof of Corollary~\ref{cor:jmyy}]
A vertex has at least $\lfloor(d-1)/2\rfloor$ unlike neighbours if and only if $\ell\le d-\lfloor(d-1)/2\rfloor=\lfloor d/2\rfloor+1=:\kappa_f$ (for $d=0$ the condition is vacuous). So the colourings of the corollary are the admissible colourings for $\kappa_\pm=\kappa_f$. This satisfies~(H1), as $2\kappa_f\ge d+1$, and it satisfies~(H2) exactly when $d\le6$: for $d\ge2$, $\lfloor d/2\rfloor+1\ge d-2$ if and only if $\lceil d/2\rceil\le3$. So Theorem~\ref{thm:colour} applies when $\Delta(G)\le6$, and the set is symmetric by Observation~\ref{obs:basic}(d). A non-empty symmetric parity interval contains $0$, or both $1$ and $-1$.
\end{proof}

\emph{Relation to the earlier statements.} For $d\le6$, $\min\{\lfloor d/2\rfloor,2\}\ge\lfloor(d-1)/2\rfloor$, so the bisection of Corollary~\ref{cor:jmyy} is contained in Corollary~\ref{cor:kstar}(b), and for $\Delta\le5$ in Corollary~\ref{cor:weak}; for $\Delta\le5$ its interval statement is the case $\kappa=\kappa_f\ge\lceil d/2\rceil$ of Section~\ref{subsec:mainproof}. What is new is the interval statement at maximum degree $6$, where the Bollob\'as--Scott bound fails. At degree $7$ the capacity $\kappa_f=4$ violates~(H2) by one unit, and Theorem~\ref{thm:colour} says nothing; see Question~\ref{q:floor}.

\subsection{Equitable \texorpdfstring{$2$}{2}-degenerate colourings}\label{subsec:ZZ}
A \emph{$d$-degenerate $k$-colouring} of $G$ is a partition of $V(G)$ into $k$ sets each inducing a $d$-degenerate graph, and it is \emph{equitable} if any two sets differ in size by at most one~\cite[p.~52]{zhang-2021-equitable-partition-networks}. Zhang and Zhang~\cite[Conjecture~1.3(1)]{zhang-2021-equitable-partition-networks} conjectured that every graph $G$ is equitably $d$-degenerate $k$-colourable for every $k\ge\lceil(\Delta(G)+1)/(d+1)\rceil$; see also~\cite[Conjecture~1.5]{gao-2026-equitable-tree-colouring}. For $\Delta=4$ and $d=2$ it asks for $k\ge2$. The results~\cite[Theorem~3.5]{zhang-2021-equitable-partition-networks} (for $(d+1)$-degenerate graphs and $k\ge\max\{\lceil\Delta/(d+1)\rceil,2\}$) and~\cite[Theorem~1.6]{gao-2026-equitable-tree-colouring} (for $k\ge\Delta/d+1$) do not cover $k=2$ for $4$-regular graphs.

\begin{corollary}\label{cor:ZZ}
Every graph of maximum degree at most $4$ has an equitable $2$-colouring in which both colour classes induce subgraphs of maximum degree at most $2$, hence $2$-degenerate graphs. Consequently, Conjecture~1.3(1) of~\cite{zhang-2021-equitable-partition-networks} holds for $d=2$ and every graph of maximum degree at most $4$, and for $d=3$ and every graph of maximum degree at most $5$.
\end{corollary}

\begin{proof}
Let $\Delta(G)\le4$. A weakly external bisection (Corollary~\ref{cor:weak}) has at most $\lceil d(v)/2\rceil\le2$ like neighbours at every $v$, and a graph of maximum degree at most $2$ is $2$-degenerate. For the conjecture with $d=2$: if $k=1$, then $\Delta(G)\le2$ and $G$ is $2$-degenerate; $k=2$ has just been shown; for $k\ge3$ apply~\cite[Theorem~1.6]{gao-2026-equitable-tree-colouring}, which needs $k\ge4/2+1$. For $d=3$ and $\Delta(G)\le5$ the same argument works: a weakly external bisection has classes of maximum degree at most $3$; $k=1$ forces $\Delta(G)\le3$; and $k\ge3\ge5/3+1$ is covered by~\cite[Theorem~1.6]{gao-2026-equitable-tree-colouring}.
\end{proof}

To our knowledge the cases $(\Delta,d,k)=(4,2,2)$ and $(5,3,2)$ have not been treated before; \cite[Theorem~4.4]{zhang-2021-equitable-partition-networks}, \cite{kim-2021-equitable-partition-planar}, \cite[Theorem~3]{kostochka-2005-equitable-degenerate} and~\cite[Theorem~1.6]{gao-2026-equitable-tree-colouring} need more colours or planarity. The form with classes of maximum degree at most $2$ is a relaxed equitable colouring in the sense of~\cite{lih-2015-equitable-coloring-progress}. Appendix~\ref{app:ZZ} gives a second proof of the first statement that uses Theorem~\ref{thm:main} only for $4$-regular graphs.

\subsection{Partitions into two dominating sets}\label{subsec:domatic}
A set $D\subseteq V(G)$ is \emph{dominating} if every vertex outside $D$ has a neighbour in $D$, and the \emph{domination number} $\gamma(G)$ is the least size of a dominating set. Theorem~\ref{thm:colour} with capacities $d-s$ and $d-t$ gives an interval statement for lower bounds on the number of neighbours in the other class.

\begin{corollary}\label{cor:sizes}
Let $G$ be a graph, and let $s,t\colon V(G)\to\{0,1,2\}$ satisfy $s(v)+t(v)\le d(v)$ for every vertex $v$. Call a partition $V(G)=A\cup B$ an \emph{$(s,t)$-partition} if every vertex $v\in A$ has at least $s(v)$ neighbours in $B$ and every vertex $v\in B$ has at least $t(v)$ neighbours in $A$. Then the sizes $|A|$ of the $(s,t)$-partitions $(A,B)$ form a non-empty interval of integers.
\end{corollary}

\begin{proof}
Put $\kappa_+=d-s$ and $\kappa_-=d-t$, and let $A$ be the class of colour $+$. A vertex $v\in A$ with $\ell(v)$ neighbours in $A$ has $d(v)-\ell(v)$ neighbours in $B$, and $d(v)-\ell(v)\ge s(v)$ if and only if $\ell(v)\le\kappa_+(v)$; likewise for $B$ with $t$ and $\kappa_-$. So the $(s,t)$-partitions are the admissible colourings. Hypothesis~(H1) holds, since $\kappa_++\kappa_-=2d-s-t\ge d$. Hypothesis~(H2) holds, since $s,t\le2$ gives $\kappa_\pm\ge d-2$, and $s,t\le s+t\le d$ gives $\kappa_\pm\ge0$. By Theorem~\ref{thm:colour}, $\cA(G;\kappa_+,\kappa_-)$ is a non-empty parity interval. As $|A|=(n+Q(\sigma))/2$ and $q\mapsto(n+q)/2$ maps the integers $q\equiv n\pmod2$ of an interval increasingly onto the integers of an interval, the sizes $|A|$ form a non-empty interval of integers.
\end{proof}

\begin{corollary}\label{cor:domatic}
Let $G$ be a graph on $n$ vertices of minimum degree at least $2$. Then for every integer $k$ with $\gamma(G)\le k\le n-\gamma(G)$, the vertex set of $G$ is the disjoint union of two dominating sets of sizes $k$ and $n-k$. In particular, $V(G)$ is the disjoint union of two dominating sets of sizes $\lfloor n/2\rfloor$ and $\lceil n/2\rceil$.
\end{corollary}

\begin{proof}
For a partition $V(G)=A\cup B$, the set $B$ is dominating if and only if every vertex of $A$ has a neighbour in $B$, and likewise for $A$. So the partitions into two dominating sets are the $(1,1)$-partitions of Corollary~\ref{cor:sizes}, which applies because $1+1\le d(v)$ at every vertex. Let $I$ be the set of sizes $|A|$ of these partitions; it is an interval of integers. Every $k\in I$ is the size of a dominating set, so $\min I\ge\gamma(G)$. Exchanging $A$ and $B$ shows $I=\{n-k:k\in I\}$, so $\max I=n-\min I\le n-\gamma(G)$. By Ore's theorem~\cite{ore-1962-theory-graphs}, in a graph without isolated vertices the complement of a minimal dominating set is dominating. A dominating set $D$ of size $\gamma(G)$ is minimal, so $(D,V(G)\setminus D)$ is a partition into two dominating sets and $\gamma(G)\in I$. Hence $I=\{k\in\Z:\gamma(G)\le k\le n-\gamma(G)\}$. Since $\gamma(G)\in I$ and $n-\gamma(G)\in I$, we have $\gamma(G)\le n/2$, so $\gamma(G)\le\lfloor n/2\rfloor\le\lceil n/2\rceil\le n-\gamma(G)$.
\end{proof}

\begin{remark}\label{rem:domatic}
(i) \emph{Sharpness.} The hypothesis on the minimum degree is needed. In $K_{1,3}$ every leaf must lie in the class not containing the centre, so the sizes of the partitions into two dominating sets are $1$ and $3$, and the size $2$ is missing although $\gamma(K_{1,3})=1$. The hypothesis $s+t\le d$ of Corollary~\ref{cor:sizes} is needed as well. For the Petersen graph with $s=t=2$, where $s+t=4>3=d$, the $(s,t)$-partitions are the external partitions, and their sizes $|A|$ are $4$ and $6$~\cite{ban-2016-internal-partitions} (see Remark~\ref{rem:sharp}(i)).

(ii) \emph{Ore's theorem.} Ore's theorem alone yields only the two extreme sizes $\gamma(G)$ and $n-\gamma(G)$ of Corollary~\ref{cor:domatic}, for every graph without isolated vertices. The sizes strictly between them come from Theorem~\ref{thm:colour}, and $K_{1,3}$ shows that they need minimum degree at least~$2$.

(iii) \emph{Obstruction to a direct size-increasing move.} One cannot always increase the first class by one by moving a single vertex while preserving both dominating sets. Historical computations reported graphs of minimum degree at least $2$ with a partition $(A,B)$ into two dominating sets, $|A|<n-\gamma(G)$, from which no single vertex can be moved from $B$ to $A$ without destroying the property (Appendix~\ref{app:comp}, item~\ref{it:domatic}). The complete original logs for this enumeration are not part of the present supplementary records. This does not exclude other paths through admissible partitions. The proof of Theorem~\ref{thm:colour} instead allows colourings that are not admissible.
\end{remark}

\section{The threshold six}\label{sec:deg6}

\begin{figure}[ht]
\centering
\begin{tikzpicture}[blob/.style={circle,draw,minimum size=7mm,inner sep=0pt}]
\node[blob,double,label=below left:{$B_0$}] (b0) at (216:1.4) {$3$};
\node[blob,label=below:{$B_3$}] (b3) at (288:1.4) {$1$};
\node[blob,label=above:{$B_6$}] (b6) at (0:1.4) {$1$};
\node[blob,label=above right:{$B_2$}] (b2) at (72:1.4) {$3$};
\node[blob,label=above left:{$B_5$}] (b5) at (144:1.4) {$3$};
\node[blob,label=above:{$B_1$}] (b1) at (3.0,0) {$2$};
\node[blob,label=above:{$B_4$}] (b4) at (4.6,0) {$5$};
\draw (b0)--(b3)--(b6)--(b2)--(b5)--(b0);
\draw (b6)--(b1)--(b4);
\end{tikzpicture}
\caption{The graph $H$ of Proposition~\ref{prop:deg6}, a $5$-cycle $0\,3\,6\,2\,5$ with the path $6\,1\,4$ attached. The node $B_i$ contains $p_i$ vertices. The doubled node $B_0$ induces a triangle, the other blobs are independent sets, and each edge of $H$ stands for all edges between its two blobs.}\label{fig:deg6}
\end{figure}
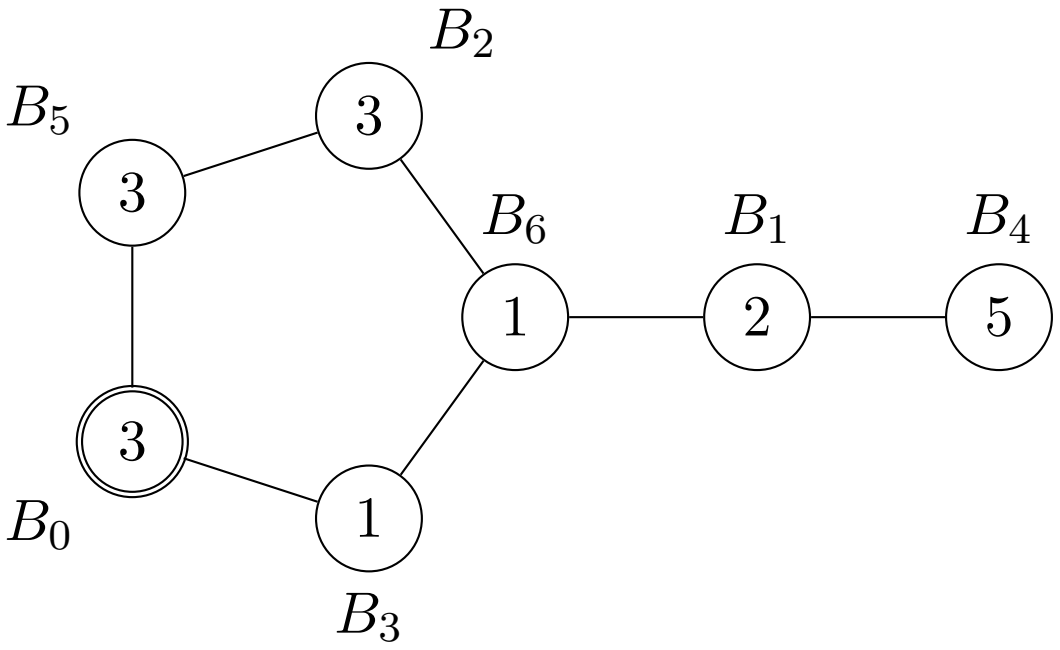

\begin{proposition}\label{prop:deg6}
Let $H$ be the graph with vertex set $\{0,1,\dots,6\}$ and edges $03$, $05$, $14$, $16$, $25$, $26$, $36$, and let $(p_0,\dots,p_6)=(3,2,3,1,5,3,1)$. Let $\Gsix$ be the graph obtained from $H$ by replacing each vertex $i$ by a set $B_i$ of $p_i$ vertices, where $B_0$ induces a triangle and every other $B_i$ is independent, and by joining every vertex of $B_i$ to every vertex of $B_j$ for each edge $ij$ of $H$ (Figure~\ref{fig:deg6}). Then $\Gsix$ is a connected graph with $18$ vertices, $40$ edges and maximum degree $6$, all of whose degrees are even, and $\Gsix$ has neither a weakly external nor an external bisection.
\end{proposition}

So the least maximum degree of a graph without a weakly external bisection is exactly $6$; Corollary~\ref{cor:weak} and $K_{5,7,9}$ alone place it between $6$ and $16$. An enumeration of all $2^{18}$ colourings confirms the proof below and gives $\cA(\Gsix)=\{-6,-4,-2,2,4,6\}$ (Appendix~\ref{app:comp}, item~\ref{it:deg6}). Since every degree of $\Gsix$ is even, the last statement of Corollary~\ref{cor:weak} fails for degrees in $\{2,4,6\}$; the examples of~\cite[Proposition~1.2]{ji-2019-judicious-bipartitions} also have all degrees even, but maximum degree at least $16$, and odd order.

\begin{proof}[Proof of Proposition~\ref{prop:deg6}]
A vertex of $B_i$ is adjacent to every vertex of the sets $B_j$ with $ij\in E(H)$ and, if $i=0$, to the two other vertices of $B_0$. So the vertices of $B_0$ have degree $p_3+p_5+2=6$, those of $B_1$, $B_5$ and $B_6$ have degree $p_4+p_6=6$, $p_0+p_2=6$ and $p_1+p_2+p_3=6$, those of $B_2$ and $B_3$ have degree $p_5+p_6=4$ and $p_0+p_6=4$, and those of $B_4$ have degree $p_1=2$. The number of edges is $3+\sum_{ij\in E(H)}p_ip_j=40$. Since $H$ is connected and has no isolated vertex, $\Gsix$ is connected. Since every degree is even, the external and the weakly external colourings of $\Gsix$ coincide, and the capacity $\lceil d(v)/2\rceil$ is $3$ on $B_0$, $B_1$, $B_5$ and $B_6$, $2$ on $B_2$ and $B_3$, and $1$ on $B_4$.

Suppose that $\Gsix$ has a weakly external bisection. Since $n=18$, its classes have $9$ vertices each; call their colours red and blue. Exchanging the colours if necessary, we may assume that the vertex of $B_6$ is red. Let $r_i$ be the number of red vertices in $B_i$. A red vertex of $B_i$ has $\sum_{j:\,ij\in E(H)}r_j$ red neighbours, plus $r_0-1$ if $i=0$; a blue vertex has $\sum_{j:\,ij\in E(H)}(p_j-r_j)$ blue neighbours, plus $p_0-r_0-1$ if $i=0$.

\emph{The set $W$.} Let $W=B_1\cup B_4\cup B_6$. A vertex of $B_4$ has its two neighbours in $B_1$ and capacity $1$, so the two vertices of $B_1$ do not both have its colour. If both vertices of $B_1$ are red, then all of $B_4$ is blue; if both are blue, then all of $B_4$ is red. If $B_1$ has one vertex of each colour, then its red vertex has $r_4+1\le3$ red neighbours, counting the vertex of $B_6$, and its blue vertex has $5-r_4\le3$ blue neighbours, so $r_4=2$. Hence $W$ has $3$, $6$ or $4$ red vertices according as $r_1=2$, $0$ or $1$. The vertex of $B_6$ is red and has capacity $3$, so
\[
\text{(B$_6$)}\qquad r_1+r_2+r_3\le3.
\]
Let $U=B_0\cup B_2\cup B_3\cup B_5$ and $s=r_0+r_2+r_3+r_5$, the number of red vertices in $U$; it is $9$ minus the number of red vertices in $W$. So one of the following holds: (a) $r_1=2$, $s=6$ and $r_2+r_3\le1$; (b) $r_1=0$ and $s=3$; (c) $r_1=1$, $s=5$ and $r_2+r_3\le2$. In particular $s\in\{3,5,6\}$.

\emph{The set $U$.} Recall that the vertex of $B_6$ is red. Each condition below applies when the set in question contains a vertex of the stated colour.
\begin{itemize}
\item[(B$_2$)] A red vertex of $B_2$ gives $r_5+1\le2$, and a blue one gives $3-r_5\le2$. So $r_2\ge1$ implies $r_5\le1$, and $r_2\le2$ implies $r_5\ge1$.
\item[(B$_3$)] If $r_3=1$, the red vertex of $B_3$ gives $r_0+1\le2$; if $r_3=0$, the blue one gives $3-r_0\le2$. So $r_3=1$ implies $r_0\le1$, and $r_3=0$ implies $r_0\ge1$.
\item[(B$_5$)] A red vertex of $B_5$ gives $r_0+r_2\le3$, and a blue one gives $(3-r_0)+(3-r_2)\le3$, that is, $r_0+r_2\ge3$.
\item[(B$_0$)] A red vertex of $B_0$ gives $(r_0-1)+r_3+r_5\le3$.
\end{itemize}

\emph{Cases on $r_5$.} If $r_5=0$, then $r_2=3$ by (B$_2$), and (B$_6$) gives $r_1=r_3=0$. This is case (b), so $s=r_0+3=3$ and $r_0=0$, contrary to (B$_3$).

If $r_5=3$, then $r_2=0$ by (B$_2$). If $r_0\ge1$, then (B$_0$) gives $r_0-1+r_3\le0$, so $r_0=1$ and $r_3=0$; if $r_0=0$, then $r_3=1$ by (B$_3$). In both cases $r_0+r_3=1$, so $s=4$, which is impossible.

If $r_5=2$, then $r_2=0$ by (B$_2$), and $B_5$ has a blue vertex, so $r_0\ge3$ by (B$_5$); thus $r_0=3$. Then $r_3=0$ by (B$_3$), and (B$_0$) gives $2+0+2\le3$, a contradiction.

If $r_5=1$, then $B_5$ has vertices of both colours, so $r_0+r_2=3$ by (B$_5$), and $s=4+r_3$. Since $s\ne4$, we get $r_3=1$ and $s=5$. This is case (c), so $r_2\le1$ and $r_0\ge2$, contrary to (B$_3$).

So no weakly external bisection exists.
\end{proof}

\section{An algorithm}\label{sec:algo}
The proof of Theorem~\ref{thm:colour} argues about the minimum $m$ over all colourings. For maximum degree at most $5$ it becomes an algorithm once the sets $R(\sigma)$ are replaced by explicit sequences of descents and $m$ by the level of the current object.

\begin{theorem}\label{thm:algo}
Let $G$ and $\kappa_\pm$ be as in Theorem~\ref{thm:colour}, with $\Delta(G)\le5$, $n$ vertices and $e$ edges. There is an algorithm that, given admissible colourings $\alpha$ and $\beta$ and an integer $q_0\equiv n\pmod2$ with $Q(\alpha)\le q_0\le Q(\beta)$, returns an admissible colouring of charge $q_0$. It performs $O(e(n+e))$ descents and $O(n+e)$ other single flips, which is $O(n^2)$ in all, and it can be implemented to run in time $O(n^2)$.
\end{theorem}

\begin{proof}
If $e=0$, then every colouring is admissible by~(H2); give exactly $(n+q_0)/2$ vertices colour $+$ and return it. If $q_0\in\{Q(\alpha),Q(\beta)\}$, return $\alpha$ or $\beta$. In what follows $e\ge1$. Call a sink of charge $q_0$ a \emph{target}, and give every other sink $\tau$ the side $+$ if $Q(\tau)>q_0$ and $-$ if $Q(\tau)<q_0$.

\emph{Certificates.} A \emph{certificate} at $\sigma$ is a list of descent vertices, together with the terminal sink charge (and hence its side), specifying a sequence of descents from $\sigma$ that ends at a sink. One is computed by applying descents until no vertex is eligible, with at most $(\En(\sigma)-\En_{\min})/2$ descents by~(D), where $\En_{\min}$ is the least energy; if the sink reached is a target, the algorithm stops. If $x$ is eligible in $\sigma$ and $C$ is a certificate at $\sigma^x$, then $x\cdot C$ is the certificate at $\sigma$ that flips $x$ first and then follows $C$.

\emph{Objects.} An \emph{M-object} $(\sigma;C_+,C_-)$ consists of a colouring and certificates at it of sides $+$ and $-$; its level is $\En(\sigma)$. A \emph{P-object} $(\sigma,v;C,C')$ consists of a lateral pair $\{\sigma,\sigma^v\}$ and certificates at $\sigma$ and $\sigma^v$ of different sides; its level is $\lambda\{\sigma,\sigma^v\}$. Every object has level at least $\En_{\min}+2$: an M-object is not a sink, and a P-object has an end that is not a sink, since two sink ends would be non-target sinks of different sides with charges differing by $2$.

\emph{Walks.} Given a walk $\sigma_0,\dots,\sigma_k$ of single flips and certificates at $\sigma_0$ and $\sigma_k$ of different sides, compute certificates $C_i$ at the inner colourings, take the first $i$ with $C_i$ and $C_{i+1}$ of different sides, and let $\sigma_{i+1}=\sigma_i^x$. Return the M-object $(\sigma_i;C_i,x\cdot C_{i+1})$ if $x$ is eligible in $\sigma_i$, the M-object $(\sigma_{i+1};C_{i+1},x\cdot C_i)$ if $x$ is eligible in $\sigma_{i+1}$, and otherwise the P-object $(\sigma_i,x;C_i,C_{i+1})$ (Observation~\ref{obs:basic}(e)). Its level is at most $\max_i\En(\sigma_i)$.

\emph{Reduction.} An object of level $\lambda$ is replaced by one of smaller level, following Lemmas~\ref{lem:nomixed}--\ref{lem:top}; no step uses the sets $R$ or $m$.
\begin{itemize}
\item M-object $(\sigma;C_+,C_-)$. Let $u$, $w$ be the first flips of $C_+$, $C_-$. If $u=w$, the remainders form an M-object at $\sigma^u$, of level at most $\lambda-2$. If $u\ne w$, apply the walk procedure to $\sigma^u,\sigma^{uw},\sigma^w$; as in Lemma~\ref{lem:nomixed}, all energies are at most $\lambda-2$.
\item P-object $(\sigma,v;C,C')$, $\sigma'=\sigma^v$, case~(i): some $u$ is eligible in both ends. Compute certificates $D$ at $\sigma^u$ and $D'$ at $\sigma'^u$. If $D$ has a side different from that of $C$, reduce the M-object at $\sigma$ formed by $C$ and $u\cdot D$, of level at most $\lambda$; similarly for $D'$ and $C'$. Otherwise apply the walk procedure to $\sigma^u,\sigma'^u$, of level at most $\lambda-2$.
\item P-object, case~(ii): no vertex is eligible in both ends. Then the conclusion of Lemma~\ref{lem:pivot}(b) holds, since its proof uses only this fact, Lemma~\ref{lem:flip} and~\eqref{eq:active}. If neither end is a sink, take $a$ eligible in $\sigma$ and $c$ eligible in $\sigma'$ and compute certificates $D_0$ at $W_0=\sigma^a$ and $D_3$ at $W_3=\sigma'^c$. If $D_0$ has a side different from that of $C$, reduce the M-object at $\sigma$ formed by $C$ and $a\cdot D_0$; similarly for $D_3$ and $C'$; otherwise apply the walk procedure to $W_0,\dots,W_3$, of level at most $\lambda-2$ by the proof of Lemma~\ref{lem:sink}. If exactly one end $\tau_0$ is a sink, let $\tau_1$ be the other end, with certificate $C_1$. If $\En(\tau_0)<\En(\tau_1)$, take $a$ eligible in $\tau_1$ and a certificate $D$ at $\tau_1^a$; if its side differs from that of $C_1$, reduce the M-object at $\tau_1$ formed by $C_1$ and $a\cdot D$, and otherwise apply the walk procedure to $\tau_0,\tau_0^a,\tau_1^a$, of level less than $\lambda$ by the proof of Lemma~\ref{lem:top}. The case $\En(\tau_0)\ge\En(\tau_1)$ cannot occur: then $\ell_{\tau_1}(v)\le t_{\tau_1}(v)$ by Lemma~\ref{lem:eflip}, the set $Y$ of eligible vertices of $\tau_1$ lies in $L_{\tau_1}$, and $|Y|\le\lfloor t_{\tau_1}(v)\rfloor\le2$ by~(T2), as $d(v)\le5$. Items~1--4 of the proof of Lemma~\ref{lem:window}, which use only these facts, laterality and Lemma~\ref{lem:interval}, put the sink of $C_1$ within charge distance $2$ of $Q(\tau_0)$, which is impossible for a sink of the other side.
\end{itemize}

\emph{Count.} Start with the walk from $\alpha$ to $\beta$ through the at most $n$ vertices at which they differ, with the empty certificates, of sides $-$ and $+$. Each round finds a target or lowers the level, by at least $1$ by~(I). Since $0\le c\le e$ and $0\le\theta\le d$ by~(H2), so that $\sum_v|h_v|\le e$, all energies lie in an interval of length at most $3e$, and there are at most $3e-1$ rounds. Each round computes at most $4$ certificates, the first walk at most $n-1$, and a certificate has at most $3e/2$ descents. So there are at most $(n-1+4(3e-1))\cdot3e/2\le(n-1+12e)\cdot3e/2$ descents, and the walks use $O(n+e)$ further logical flips. Since $e\le5n/2$, this is $O(n^2)$. For the running-time claim, store adjacency lists, the colour array, like-degrees, current energy and a set of eligible vertices supporting constant-time insertion, removal and extraction. With $\Delta\le5$, every flip and the corresponding updates take $O(1)$ RAM operations. A certificate can be constructed by initialising a working state in $O(n+e)$ time and executing its $O(e)$ descents. Scanning the at most $n$ vertices to inspect eligible sets, and copying a certificate list of length $O(e)$, are allowed at each of the $O(e)$ rounds. Thus total RAM time is $O((n+e)^2)=O(n^2)$. The stated flip count counts flips in logical certificate computations; physical restoration of mutable working states is extra, bounded by the same asymptotic time. For binary-encoded unbounded input capacities, input reading costs its own bit length; one may first truncate each capacity to its vertex degree as explained in Appendix~\ref{app:comp}.
\end{proof}

Applied to admissible colourings of charges $\min\cA$ and $\max\cA$, the proof of Theorem~\ref{thm:algo} is a second proof of Theorem~\ref{thm:colour} for maximum degree at most $5$.

\begin{corollary}\label{cor:algo}
A weakly external bisection of a simple graph of maximum degree at most $5$ with $n$ vertices and $e$ edges can be computed with at most $2e^2+ne/2+e$ descents and improving flips and $O(n+e)$ other single flips; this is $O(n^2)$. For graphs of maximum degree at most $5$, the bisections of Corollary~\ref{cor:orient}, and those of Corollary~\ref{cor:halfext}, can be computed with $O(n^2)$ flips.
\end{corollary}

\begin{proof}
If $e=0$, colour exactly $\lceil n/2\rceil$ vertices $+$ and the rest $-$, and return this bisection. Take $\kappa_\pm=\lceil d/2\rceil$, so $\En=c$. Starting from any colouring, flip vertices with more like than unlike neighbours while there are any; each such flip enlarges the cut, so there are at most $e$ of them. The result $\alpha$ has $\ell_\alpha\le\lfloor d/2\rfloor$, so $\alpha$ and $-\alpha$ are weakly external. If $|Q(\alpha)|\le1$, return $\alpha$; otherwise order $\alpha$ and $-\alpha$ by increasing charge before applying Theorem~\ref{thm:algo}, with $q_0\in\{0,1\}$ chosen to have the parity of $n$. For $e\ge1$, the levels are integers in $[2,e]$, so there are at most $e-1$ rounds, each certificate has at most $e/2$ descents, and there are at most $e+(n-1+4(e-1))\cdot e/2\le2e^2+ne/2+e$ descents and improving flips. For Corollaries~\ref{cor:orient} and~\ref{cor:halfext} the same $\alpha$ and $-\alpha$ are admissible; order the pair by charge before applying Theorem~\ref{thm:algo} with $q_0=\pm(n\bmod2)$.
\end{proof}

\begin{theorem}[polynomial interpolation at arbitrary degree]\label{thm:all-degree-algo}
Let $G$ be a finite simple graph on $n$ vertices and $e$ edges, and let integer capacities $\kappa_\pm$ satisfy~\textup{(H1)} and~\textup{(H2)}. Given admissible colourings $\alpha,\beta$ and a charge $q_0\equiv n\pmod2$ with $Q(\alpha)\le q_0\le Q(\beta)$, an admissible colouring of charge $q_0$ can be found in polynomial time. For $e\ge1$, the algorithm makes $O(e(n+e(\Delta+1)))$ logical single-vertex flips in its descent certificates and walks; in particular this is $O(n^5)$ for simple graphs. The sharper bounds of Theorem~\ref{thm:algo} continue to hold when $\Delta\le5$.
\end{theorem}

\begin{proof}
If $q_0=Q(\alpha)$ or $q_0=Q(\beta)$, return the corresponding input colouring. The case $e=0$ is immediate as in Theorem~\ref{thm:algo}, so suppose $e\ge1$ and $Q(\alpha)<q_0<Q(\beta)$. Use the definitions of target, sides, descent certificates, M-objects and P-objects, and the walk procedure from that proof. Whenever a newly computed certificate ends at a target, return its sink. Otherwise the certificates have sides $+$ and $-$, and the charges of sinks bearing different sides differ by at least $4$. No P-object can have two sink ends, since its ends differ in charge by $2$.

For an object $O$ of level $\lambda$ assign the lexicographic rank
\[
 \mathcal M(O)=\begin{cases}
  (\lambda,1,\ell_{\tau_1}(v)),&\text{if $O$ is a P-object with one sink end $\tau_0$,}\\
  &\text{with $\tau_1=\tau_0^v$ and $\En(\tau_0)\ge\En(\tau_1)$;}\\
  (\lambda,0,0),&\text{otherwise.}
 \end{cases}
\]
All entries are integers except for the energy level $\lambda$, and energy levels lie in one translate of $\mathbb Z$ by~(I). We show that a non-target object can be replaced by an object of smaller rank, allowing an immediate M-object reduction to be combined into one step.

The M-object reduction and the P-object reductions for a common eligible vertex, or for two non-sink ends, in Theorem~\ref{thm:algo} use no maximum-degree bound. They produce an object at strictly smaller energy level or an M-object at the current level whose immediate reduction strictly lowers the level. The same holds for a P-object with one sink end $\tau_0$ satisfying $\En(\tau_0)<\En(\tau_1)$, by the three-flip walk in that proof. Thus all these cases strictly decrease $\mathcal M$ (possibly in a combined step).

It remains to treat a P-object with the unique sink $\tau_0$ at the upper end: $\En(\tau_0)\ge\En(\tau_1)$, with pivot $v$ and a descent certificate $C_1$ at $\tau_1$. Put $s=\operatorname{side}(\tau_0)$ and $\eps=\tau_1(v)$. Let $y$ be the first vertex flipped by $C_1$. The local argument in Lemma~\ref{lem:pivot}(b), whose last implication only uses the absence of a common eligible vertex, applies here: in this case $\tau_0$ has no eligible vertex, so $y\sim v$, $y\ne v$, $\tau_1(y)=\tau_0(y)=\eps$ and
\[
 \ell_{\tau_1}(y)=\kappa_\eps(y)+1,\qquad
 \ell_{\tau_0}(y)=\kappa_\eps(y).
\]
Write $z=\tau_0^y$ and $w=\tau_1^y=z^v$. Formulae~(N) and~(D) yield
\[
 \En(z)\le\En(\tau_0)\le\lambda,\qquad
 \En(w)\le\En(\tau_1)-2\le\lambda-2.
\]
Deleting the first flip of $C_1$ supplies a certificate at $w$ of side $-s$.

We claim that every maximal sequence of descents starting at $z$ terminates at a target or at a sink of side $s$. Indeed $y$ has the opposite colour in $z$ and
\[
 \ell_z(y)=d(y)-\kappa_\eps(y)\le\kappa_{-\eps}(y)
 \quad\text{and}\quad \ell_z(y)\le2
\]
by~(H1) and~(H2). As $\tau_0$ is a sink, removing $y$ does not create violations in the colour-$\eps$ subgraph. In the colour-$-\eps$ subgraph, any newly over-capacity neighbour is adjacent to $y$; deleting the at most two edges of that subgraph incident with $y$ leaves it admissible. Thus $r_\eps(z)=0$ and $r_{-\eps}(z)\le2$, with the excesses of Lemma~\ref{lem:interval}. That lemma, together with $\#_+(z)=\#_+(\tau_0)-\eps$, puts every sink $\rho$ reachable from $z$ in the charge window
\[
 |Q(\rho)-Q(\tau_0)|\le2.
\]
Such a non-target sink cannot belong to side $-s$, because opposite-side sink charges differ by at least $4$. Compute one certificate at $z$; it either reaches a target or has side $s$.

Now apply the walk procedure to the single edge $z,w$, with these two certificates. An eligible flip at either end produces an M-object of level at most $\lambda$; if that level is $\lambda$, the second rank entry changes from $1$ to $0$, and otherwise the first entry decreases. If the flip is lateral, the P-object obtained has level at most $\lambda$. At level $\lambda$, its second rank entry is $0$ unless it again has a unique sink at its upper end. In the latter case the upper sink must be $z$, since $\En(w)\le\lambda-2$, and the pivot is $v$. Because $y$ was a like-neighbour of $v$ in $\tau_1$, its flip reduces the new non-sink end's like-degree at $v$:
\[
 \ell_w(v)=\ell_{\tau_1}(v)-1.
\]
Hence the third rank entry strictly decreases. In every case the rank decreases.

Finally $0\le c\le e$ and $|\sum_v h_v\sigma(v)|\le\sum_v|h_v|\le e$, so there are at most $3e+1$ energy levels and $O(e(\Delta+1))$ possible ranks. A certificate uses $O(e)$ descents by~(D); the initial walk needs at most $n-1$ certificates and each rank reduction uses a bounded number more. This gives $O(e(n+e(\Delta+1)))$ logical flips. For an explicit RAM implementation, initialise each working state in $O(n+e)$, maintain degrees and eligibility in $O(\Delta+1)$ time per flip, and copy certificates of length $O(e)$ where needed. For example $O((n+e(\Delta+1))(n+e+e(\Delta+1)))$ operations suffice after truncating capacities to $d(v)$, besides the time to read binary input capacities. There is no non-target object of minimal rank, so the algorithm must terminate at a target.
\end{proof}

\begin{proposition}[complexity of extreme charges]\label{prop:np-hard}
For cubic planar graphs equipped with the symmetric Bollob\'as--Scott capacities, computing $\max\cA(G)$ is NP-hard. The decision problem $\max\cA(G)\ge n-2k$ is NP-complete for cubic planar graphs and integer $k$.
\end{proposition}
\begin{proof}
In a cubic graph weakly external colourings are precisely partitions into two dominating sets: every vertex must have at least one neighbour in the opposite class. By Corollary~\ref{cor:domatic}, their class sizes range from $\gamma(G)$ to $n-\gamma(G)$, whence $\max\cA(G)=n-2\gamma(G)$. Dominating Set is NP-complete already for cubic planar graphs by Kikuno, Yoshida and Kakuda~\cite{kikuno-1980-dominating}. Thus computing this extreme charge is NP-hard, and asking whether it is at least $n-2k$ is NP-hard as well. A colouring witnessing the inequality can be checked in polynomial time, so the decision problem belongs to NP.
\end{proof}

\begin{remark}[interpolation versus optimisation]\label{rem:algoscope}
Theorem~\ref{thm:all-degree-algo} interpolates between \emph{given} admissible colourings on either side of the target; it does not compute an extreme admissible charge. Proposition~\ref{prop:np-hard} shows that the latter task is NP-hard even for ordinary symmetric Bollob\'as--Scott capacities with $\Delta=3$. For the more general colour-dependent model a separate reduction is available: on a graph of maximum degree at most $3$, take $\kappa_+\equiv1$ and $\kappa_-=d$, satisfying~(H1) and~(H2). Then $\max\cA=2\,\mathrm{diss}(G)-n$, where $\mathrm{diss}(G)$ is the dissociation number, whose computation is NP-hard already for bipartite graphs of maximum degree at most $3$~\cite{boliac-2004-dissociation}. The theorem does not assert interpolation for the Bollob\'as--Scott capacities at degrees $6$ or more where~(H2) fails.
\end{remark}

\section{Even degree at least six}\label{sec:even}

This section shows where the charge-window method under~(H2) stops. Let every degree of $G$ be even and $\kappa_\pm=d/2$. Then weakly external and external colourings coincide, (H1) holds with equality, $\En=c$, and every lateral flip is neutral. Hypothesis~(H2) fails at every vertex of degree $d\ge6$, since $d/2<d-2$.

For $2k$-regular graphs with $k\le2$, Theorem~\ref{thm:main} gives both the interval property and an external bisection. At $d=6$ the interval property fails, already for regular graphs: $K_{2,6}$ (Proposition~\ref{prop:N1}) and the $6$-regular graph $\Theta_{20}$ (Proposition~\ref{prop:theta}) have gaps. Whether every $6$-regular graph has an external bisection is open (Question~\ref{q:sixreg}); counterexamples at larger even degrees are described in a companion manuscript~\cite[Theorem~2(2)]{shapko-2026-regular-companion}. Regularity cannot be replaced by evenness of all degrees there: $\Gsix$ has no external bisection.

\begin{proposition}\label{prop:evendescent}
Let $G$ be a graph in which every degree is even, with $\kappa_\pm=d/2$, and assign sides to the sinks so that both occur. Then Lemmas~\ref{lem:meet}--\ref{lem:top} hold. Consequently, for every partition of the sinks into two non-empty classes there are a sink $\tau$ and a vertex $v$ with $\ell_\tau(v)=d(v)/2$ such that every sink reachable from $\tau^v$ by descents lies in the class not containing $\tau$.
\end{proposition}

\begin{proof}
Lemmas~\ref{lem:meet}--\ref{lem:top} use only~(H1), which holds here (end of Section~\ref{subsec:pivot}). Take the two classes as sides and $P\in\cP$, with pivot $v$. By Lemma~\ref{lem:sink} one end $\tau$ is a sink; $\{\tau,\tau^v\}$ is lateral, so $\ell_\tau(v)=d(v)/2$; and $R(\tau^v)$ is the singleton of the other side by Lemma~\ref{lem:pivot}(a) and~(R4).
\end{proof}

Say that $G$ has property~\textup{(P)} if, for every sink $\tau$ and every vertex $v$ with $\ell_\tau(v)=d(v)/2$, some sink reachable from $\tau^v$ by descents has charge at least $Q(\tau)-2$.

\begin{remark}\label{rem:reduction}
If every degree of $G$ is even and $G$ has property~\textup{(P)}, then $\cA(G)$ is a parity interval. Indeed, let $q_0$ be a gap with sides as in Section~\ref{subsec:end}, and let $\tau$, $v$ be as in Proposition~\ref{prop:evendescent}. If $\tau$ has side $+$, the sinks reachable from $\tau^v$ have charge at most $q_0-2\le Q(\tau)-4$, contrary to~(P). If $\tau$ has side $-$, apply~(P) to $-\tau$: the sinks reachable from $(-\tau)^v$ are the colourings $-\rho$ with $\rho$ reachable from $\tau^v$, of charge at most $-q_0-2$, while~(P) asks for one of charge at least $Q(-\tau)-2\ge-q_0$.
\end{remark}

\begin{remark}\label{rem:Pd4}
Every $4$-regular graph has property~\textup{(P)}, in the form that every sink reachable from $\tau^v$ has charge in $[Q(\tau)-2,Q(\tau)+2]$. By Lemma~\ref{lem:flip}, the eligible vertices of $\tau^v$ are among the two neighbours of $v$ of colour $-\tau(v)$, so, as in items~2--4 of Lemma~\ref{lem:window}, one excess of $\tau^v$ vanishes and the other is at most $2$, and Lemma~\ref{lem:interval} applies, since $\kappa=2$ meets~(H2) at degree $4$.
\end{remark}

\begin{proposition}\label{prop:N1}
For $s\ge1$, the complete bipartite graph $K_{2,2s}$ has $\cA(K_{2,2s})=\{-(2s-2),\,0,\,2s-2\}$. For $s\ge3$ this is not a parity interval.
\end{proposition}

\begin{proof}
Let $h_1,h_2$ be the hubs, of capacity $s$, and the other vertices the leaves, of capacity $1$. If $\sigma(h_1)=\sigma(h_2)=\eps$, a leaf of colour $\eps$ would have two like neighbours, so all leaves have colour $-\eps$; this colouring is external of charge $2\eps-2s\eps$. If $\sigma(h_1)\ne\sigma(h_2)$, every leaf has one like neighbour, and $h_i$ has as many like neighbours as there are leaves of its colour; external requires exactly $s$ leaves of each colour, and the charge is $0$.
\end{proof}

So~(P) fails for $K_{2,2s}$ with $s\ge3$, and it fails at a hub. Let $\tau$ give $h_1$ colour $+$, $h_2$ colour $-$ and $s$ leaves each colour. In $\tau^{h_1}$ the $s$ leaves of colour $-$ have two like neighbours each, every maximal sequence of descents flips exactly these, and it ends at the sink of charge $2s-2=Q(\tau)+2s-2$. Applying the same argument to the colour-reversed sink $-\tau$, every maximal descent sequence from $(-\tau)^{h_1}$ ends at a sink of charge $Q(-\tau)-(2s-2)<Q(-\tau)-2$ when $s\ge3$, which violates property~(P). Since Proposition~\ref{prop:evendescent} applies to $K_{2,2s}$, only the last step of the proof fails. The next proposition shows that regularity does not repair it. For $s=3$, with the gap $q_0=2$, the pair $\{\tau,\tau^{h_1}\}$ is a pivot pair of least level $6$, with $\ell_{\tau^{h_1}}(h_1)=3$ and $r_-(\tau^{h_1})=3$.

\begin{proposition}\label{prop:theta}
Let $\theta(3,3,3)$ be the graph with two vertices $x$, $y$ joined by three internally disjoint paths $x\,a_i\,b_i\,y$, $i=1,2,3$. Let $\Theta_{20}$ be obtained from it by replacing $x$ and $y$ by independent sets $X$, $Y$ of $4$ vertices, each $a_i$ and $b_i$ by independent sets $A_i$, $B_i$ of $2$ vertices, and every edge by all edges between the two sets. Then $\Theta_{20}$ is a connected, bipartite, hence triangle-free, $6$-regular graph on $20$ vertices, and
\[
\cA(\Theta_{20})=\{-4,0,4\}.
\]
So the charges of the external colourings of a $6$-regular graph need not form a parity interval. The graph $\Theta_{20}$ has an external bisection.
\end{proposition}

\begin{proof}
A vertex of $X$ is adjacent to $A_1\cup A_2\cup A_3$, a vertex of $A_i$ to $X\cup B_i$, a vertex of $B_i$ to $A_i\cup Y$, and a vertex of $Y$ to $B_1\cup B_2\cup B_3$; so every degree is $6$, and $n=4+4+6+6=20$. The graph is connected, and it is bipartite with classes $X\cup\bigcup_iB_i$ and $Y\cup\bigcup_iA_i$. The capacity is $3$ everywhere. Call the colours red and blue, and let $x,y\in[0,4]$ and $a_i,b_i\in[0,2]$ be the numbers of red vertices in $X$, $Y$, $A_i$, $B_i$. The like-degree of a vertex depends only on its colour and these numbers, so a colouring is external if and only if:
\begin{itemize}
\item[(X)] if $x\ge1$, then $\sum_ia_i\le3$; if $x\le3$, then $\sum_ia_i\ge3$;
\item[(A$_i$)] if $a_i\ge1$, then $x+b_i\le3$; if $a_i\le1$, then $x+b_i\ge3$;
\end{itemize}
and (Y), (B$_i$) hold, obtained by exchanging $x$ with $y$ and $a_i$ with $b_i$. (A blue vertex of $A_i$, for instance, has $(4-x)+(2-b_i)$ blue neighbours.)

Put $s=x+\sum_ia_i$ and $t=y+\sum_ib_i$. If $x=0$, then no $a_i\le1$ is possible, since it would need $b_i\ge3$; so $a_i=2$ for all $i$ and $s=6$. If $x=4$, then no $a_i\ge1$ is possible, so all $a_i=0$ and $s=4$. If $1\le x\le3$, then $\sum_ia_i=3$ by (X), and $s=x+3$. So $s=6,4,5,6,4$ for $x=0,1,2,3,4$, and likewise $t\in\{4,5,6\}$, with $t=5$ only if $y=2$. The number of red vertices is $s+t\in[8,12]$, so every charge $2(s+t)-20$ lies in $[-4,4]$.

Suppose $s+t=9$. By the symmetry between $(x,a)$ and $(y,b)$ we may assume $s=5$ and $t=4$, so $x=2$ and $y\in\{1,4\}$. With $x=2$, (A$_i$) says: $a_i=1$ implies $b_i=1$; $a_i=0$ implies $b_i\ge1$; and $a_i=2$ implies $b_i\le1$. If $y=4$, then all $b_i=0$, so every $a_i=2$ and $\sum_ia_i=6\ne3$, contrary to (X). If $y=1$, then (B$_i$) gives: $b_i\le1$ implies $a_i=2$. So $a_i=1$ would give $b_i=1$ and then $a_i=2$; hence every $a_i\in\{0,2\}$, and $\sum_ia_i$ is even, contrary to $\sum_ia_i=3$. So $s+t\ne9$, that is, $-2\notin\cA$. Exchanging the colours gives $s+t\ne11$, that is, $2\notin\cA$.

The values
\begin{gather*}
(x;a_1,a_2,a_3;b_1,b_2,b_3;y)=(4;0,0,0;0,0,0;4),\\ (2;1,1,1;1,1,1;2)\quad\text{and}\quad(0;2,2,2;2,2,2;0)
\end{gather*}
satisfy all conditions and have $s+t=8,10,12$. So $\cA(\Theta_{20})=\{-4,0,4\}$, and the second colouring is an external bisection.
\end{proof}

The graph $\Theta_{20}$ is $6$-connected, and its graph6 code is
\begin{center}\texttt{S??EE?oK?W@\_\textasciitilde?\textasciitilde?\textasciicircum\_Fw??\textasciitilde?B\{?Fw?Fw?}\end{center}
Four independent programs, and a fifth written for this paper, confirm $\cA(\Theta_{20})=\{-4,0,4\}$ from all $2^{20}$ colourings (Appendix~\ref{app:comp}, item~\ref{it:theta}). With the gap $q_0=2$, Proposition~\ref{prop:evendescent} applies, so by Remark~\ref{rem:reduction} property~(P) fails for $\Theta_{20}$. The mechanism is that of $K_{2,2s}$: a hub set split between the colours forces exact counts on its neighbours, and parity along the paths of length $3$ does the rest. Every vertex violates~(H2) by one unit, since $3<6-2$.

\begin{proposition}\label{prop:N2}
Let $k\ge2$ and $r\ge1$, and put $M=r(k-1)+1$. There are a connected simple $2k$-regular graph $G(k,r)$ on $r+3M$ vertices, a sink $\sigma$ and a vertex $x_1$ with $\ell_\sigma(x_1)=k$ such that every maximal sequence of descents from $\sigma^{x_1}$ ends at the same sink $\tau$, and
\[
Q(\tau)-Q(\sigma)=2\bigl(r(k-2)+1\bigr).
\]
\end{proposition}

\begin{proof}
\emph{Construction.} Take disjoint vertex sets $X=\{x_1,\dots,x_r\}$, $Y$, $O_+$ and $O_-$, with $Y=Y_1\cup\dots\cup Y_r$, $|Y_i|=k$, $Y_i\cap Y_{i+1}=\{c_i\}$ for $1\le i<r$, and $Y_i\cap Y_j=\emptyset$ for $|i-j|\ge2$; then $|Y|=M\ge k$. Let $|O_+|=|O_-|=M$. For $y\in Y$ let $a(y)\in\{1,2\}$ be the number of indices $i$ with $y\in Y_i$. The edges are: $x_iy$ for all $y\in Y_i$; a $k$-regular bipartite graph between $Y$ and $O_-$, and one between $O_+$ and $O_-$ (both exist since $M\ge k$, for instance circulants); and a bipartite graph between $X\cup Y$ and $O_+$ in which each $x_i$ has degree $k$, each $y\in Y$ has degree $k-a(y)$, and each vertex of $O_+$ has degree $k$. The last graph exists: the degrees on the side $X\cup Y$ sum to $rk+kM-\sum_ya(y)=kM$. List the $kM$ stubs of $X\cup Y$ so that the stubs of each vertex are consecutive, and join the $j$-th stub to the $(j\bmod M)$-th vertex of $O_+$; each vertex owns at most $k\le M$ consecutive stubs, so no edge is repeated. The sets $X$, $Y$, $O_\pm$ are independent and every degree is $2k$. The graph is connected: $X\cup Y$ is connected through the stars at the $x_i$ and the vertices $c_i$, and every vertex of $O_-\cup O_+$ has a neighbour in $X\cup Y$.

\emph{The sink.} Let $\sigma$ be $+$ on $X\cup O_+$ and $-$ on $Y\cup O_-$. The like-degrees are $k$ at each $x_i$, $k$ at each $y\in Y$, at most $k$ on $O_+$, and $k$ on $O_-$. So $\sigma$ is a sink and $\ell_\sigma(x_1)=k$.

\emph{The cascade.} Let $\rho$ be reachable from $\sigma^{x_1}$ by descents. By induction along the descents, $O_+$ stays $+$ and $O_-$ stays $-$: while this holds, a vertex of $O_\pm$ has $k$ unlike neighbours in $O_\mp$, so it is not eligible. A vertex $y\in Y$ of colour $-$ has like-degree $k$ plus its number of $X$-neighbours of colour $-$, and of colour $+$ at most $(k-a(y))+a(y)=k$; a vertex $x\in X$ of colour $+$ has like-degree $k$ plus its number of $Y$-neighbours of colour $+$, and of colour $-$ at most $k$. So $Y$ flips only from $-$ to $+$, $X$ only from $+$ to $-$, and each vertex flips at most once. At the end $\rho_f$ of a maximal sequence, $x_1$ is $-$. If $x_i$ is $-$, every $y\in Y_i$ is $+$, otherwise $y$ would be eligible; so $c_i$ is $+$, and $x_{i+1}$ must be $-$. Hence $\rho_f=\sigma^{X\cup Y}=:\tau$, and $Q(\tau)-Q(\sigma)=(M-r)-(r-M)=2(r(k-2)+1)$.
\end{proof}

\begin{example}\label{ex:G31}
$G(3,1)$ is $K_{4,6}$ with parts $\{0,7,8,9\}$ and $\{1,\dots,6\}$ plus the $6$-cycle $1\,4\,2\,6\,3\,5$. The sink $\sigma$ is $+$ on $\{0,4,5,6\}$, of charge $-2$; in $\sigma^0$ exactly $1,2,3$ are eligible, and every maximal sequence of descents ends at the sink that is $+$ on $\{1,\dots,6\}$, of charge $+2$.
\end{example}

\begin{remark}\label{rem:N2cons}
(i) For $k\ge3$ the displacement $2(r(k-2)+1)\ge4$ is unbounded in $r$; applied to $-\sigma$, Proposition~\ref{prop:N2} shows that $G(k,r)$ violates~(P) for every $k\ge3$. It does not show that $\cA(G(k,r))$ has a gap, nor that $\{\sigma,\sigma^{x_1}\}$ is a least pair.

(ii) The bound of Lemma~\ref{lem:interval} with capacity $k$, where~(H2) fails, is false here. At $\sigma^{x_1}$ the class $+$ has excess $0$, and deleting the $k$ edges at $x_1$ leaves the class $-$ with maximum degree $k$, so its excess is at most $k$; but the reachable sink has charge $Q(\sigma^{x_1})+2(r(k-2)+2)$, and $r(k-2)+2>k$ when $k\ge3$ and $r\ge2$. So no bound on the change of charge in terms of $k$ and these excesses can replace Lemma~\ref{lem:interval} for $2k$-regular graphs.
\end{remark}

\section{Composition}\label{sec:comp}

Theorem~\ref{thm:main} needs no connectivity, so a gluing of graphs of maximum degree at most $5$ matters only if it creates vertices of degree at least $6$. This section treats gluing at one vertex and Cartesian products. Throughout, $\kappa_\pm$ are capacities, and a vertex $w$ is \emph{admissible} in a colouring $\sigma$ if $\ell_\sigma(w)\le\kappa_\sigma(w)$. A parity interval is a set $\{a,a+2,\dots,b\}$ with $a\le b$; the empty set is not one.

\subsection{Pinning}\label{subsec:pin}

\begin{lemma}[pinning]\label{lem:pin}
Let $G$ be a graph on $n$ vertices, let $S\subseteq V(G)$, let $\kappa_\pm$ satisfy~\textup{(H1)} and~\textup{(H2)} at every vertex of $V\setminus S$, and let $\pi\colon S\to\{\pm\}$. Consider the colourings $\sigma$ with $\sigma|_S=\pi$ in which every vertex outside $S$ is admissible; no condition is imposed at the vertices of $S$. Their charges form a non-empty parity interval of the parity of $n$.
\end{lemma}

\begin{proof}
We build pairs $(S_i,\pi_i)$ with $S_0=S$, $\pi_0=\pi$, $S_{i+1}\supsetneq S_i$ and $\pi_{i+1}$ extending $\pi_i$; ``admissible'' always refers to the original capacities. For $w\notin S_i$ and $X\in\{\pm\}$ let $s^i_X(w)$ be the number of neighbours $x\in S_i$ of $w$ with $\pi_i(x)=X$, and put $d_i(w)=d(w)-|N(w)\cap S_i|$, $\kappa^i_X(w)=\kappa_X(w)-s^i_X(w)$ and $H_i=G-S_i$. For a colouring $\sigma$ extending $\pi_i$ and $w\notin S_i$, the like neighbours of $w$ in $S_i$ are exactly the $s^i_{\sigma(w)}(w)$ neighbours in $S_i$ of colour $\sigma(w)$. Hence:
\begin{enumerate}
\item[(a)] $\ell^G_\sigma(w)=\ell^{H_i}_\sigma(w)+s^i_{\sigma(w)}(w)$, so $w$ is admissible in $G$ if and only if $\ell^{H_i}_\sigma(w)\le\kappa^i_{\sigma(w)}(w)$;
\item[(b)] $\kappa^i_+(w)+\kappa^i_-(w)\ge d(w)-|N(w)\cap S_i|=d_i(w)$, by~(H1) in $G$;
\item[(c)] $\kappa^i_X(w)\ge d(w)-2-|N(w)\cap S_i|=d_i(w)-2$, by~(H2) in $G$.
\end{enumerate}
If $\kappa^i_X(w)\ge0$ for all $w\notin S_i$ and both $X$, stop. Otherwise choose $w\notin S_i$ and $X$ with $\kappa^i_X(w)<0$. By~(c), $d_i(w)\le1$, and by~(b), $\kappa^i_{-X}(w)\ge d_i(w)+1$. A colouring extending $\pi_i$ in which $w$ is admissible has $\sigma(w)=-X$, since $\sigma(w)=X$ would need $0\le\ell^{H_i}_\sigma(w)\le\kappa^i_X(w)<0$; conversely, if $\sigma(w)=-X$, then $\ell^{H_i}_\sigma(w)\le d_i(w)<\kappa^i_{-X}(w)$, so $w$ is admissible. By~(b), $X$ and $-X$ cannot both fail at $w$. Put $S_{i+1}=S_i\cup\{w\}$ and $\pi_{i+1}=\pi_i\cup\{w\mapsto-X\}$. The colourings extending $\pi_i$ in which every vertex outside $S_i$ is admissible are then exactly the colourings extending $\pi_{i+1}$ in which every vertex outside $S_{i+1}$ is admissible.

The process stops at some $(S_t,\pi_t)$. There $\kappa^t_\pm\ge0$, so by~(b) and~(c) the capacities $\kappa^t_\pm$ satisfy~(H1) and~(H2) on $H_t$. By~(a), $\sigma\mapsto\sigma|_{H_t}$ is a bijection from our colourings onto the admissible colourings of $(H_t;\kappa^t_+,\kappa^t_-)$, and $Q(\sigma)=Q(\sigma|_{H_t})+\sum_{x\in S_t}\pi_t(x)$. By Theorem~\ref{thm:colour} the charges of $(H_t;\kappa^t_\pm)$ form a non-empty parity interval of the parity of $|V(H_t)|$; shifting by the constant gives one of the parity of $|V(H_t)|+|S_t|=n$.
\end{proof}

In particular, if every vertex outside $S$ has degree at most $5$, then for every $\pi$ the charges of the colourings extending $\pi$ in which every vertex outside $S$ is weakly external form a non-empty parity interval. No bound on the number of pinned neighbours is needed: a vertex with more than $\lceil d/2\rceil$ pinned neighbours of one colour is forced to the other colour by the proof.

\subsection{Ports and \texorpdfstring{$1$}{1}-sums}\label{subsec:onesum}
Let $h$ be a vertex of $G$, with capacities on $V\setminus\{h\}$. For $\eps\in\{\pm\}$ and an integer $j\ge0$, let $S_j(G,h;\eps)$ be the set of charges $Q(\sigma)$ of the colourings $\sigma$ with $\sigma(h)=\eps$ and $\ell_\sigma(h)\le j$ in which every vertex other than $h$ is admissible. We say that $(G,h)$ has \emph{property~\textup{(K)}} if every $S_j(G,h;\eps)$ is empty or a parity interval. If~(H1) and~(H2) hold on $V\setminus\{h\}$, Lemma~\ref{lem:pin} with $S=\{h\}$ shows that $S_j(G,h;\eps)$ is a non-empty parity interval for $j\ge d(h)$; the content of~(K) is the cap $j<d(h)$ at the port $h$.

\begin{conjecture}[Lemma~K]\label{conj:K}
Let $h$ be a vertex of a graph $G$ in which every vertex other than $h$ has degree at most $5$, with the capacity $\lceil d/2\rceil$ on $V\setminus\{h\}$. Then $(G,h)$ has property~\textup{(K)}.
\end{conjecture}

\emph{Evidence.} \computed{} Historical computations reported no counterexample for connected graphs with maximum degree at most $5$ and $n\le10$, for every root $h$, both $\eps$ and every $j$ from $0$ to $d(h)$ (a reported $106{,}163{,}576$ tests at $n=10$), or for connected one-hub graphs with $n\le10$ tested at that hub (a reported $34{,}774{,}910$ tests). The complete run inputs and logs for these counts are unavailable, so they are not independently certified here (Appendix~\ref{app:comp}, item~\ref{it:comp}). By Lemma~\ref{lem:pin}, the conjecture holds unconditionally for $j\ge d(h)$.

\begin{lemma}[budgeted sumsets]\label{lem:sumset}
For $i=1,\dots,M$ let $S^i_0\subseteq S^i_1\subseteq S^i_2\subseteq\cdots$ be sets of integers, each empty or a parity interval of parity $p_i$, and each sequence eventually constant. For $J\ge0$ put
\[
\Sigma(J)=\bigcup_{j_1+\dots+j_M\le J}\bigl(S^1_{j_1}+\dots+S^M_{j_M}\bigr).
\]
Then $\Sigma(J)\subseteq\Sigma(J+1)$, and each $\Sigma(J)$ is empty or a parity interval of parity $p_1+\dots+p_M$.
\end{lemma}

\begin{proof}
Nestedness is clear, and the sum of two parity intervals is a parity interval of the summed parity. We induct on $M$; the case $M=1$ is the hypothesis. For $M\ge2$ let $T_a$ be the set $\Sigma(a)$ formed from the first $M-1$ families; by induction the $T_a$ are nested and each is empty or a parity interval. Write $S_b=S^M_b$. Since both families are nested, a term $T_a+S_b$ with $a+b\le J$ lies in $T_a+S_{J-a}$, so $\Sigma(J)=\bigcup_{a=0}^JX_a$ with $X_a=T_a+S_{J-a}$. Let $\alpha$ and $\beta$ be the least indices with $T_\alpha\ne\emptyset$ and $S_\beta\ne\emptyset$; if either does not exist, $\Sigma(J)=\emptyset$. Then $X_a\ne\emptyset$ exactly when $\alpha\le a\le J-\beta$. For consecutive $a,a+1$ in this range, both $X_a$ and $X_{a+1}$ contain the non-empty set $T_a+S_{J-a-1}$. So the non-empty $X_a$ are parity intervals of one parity, each meeting the next, and their union is a parity interval.
\end{proof}

A graph $G$ is a \emph{$1$-sum at $h$} of graphs $B_1,\dots,B_M$ if $V(G)=\bigcup_iV(B_i)$, $E(G)$ is the disjoint union of the $E(B_i)$, and $V(B_i)\cap V(B_k)=\{h\}$ for $i\ne k$. Let $d_i$ be the degree of $h$ in $B_i$, and let the capacities of $G$ on $V\setminus\{h\}$ restrict to those of the $B_i$.

\begin{theorem}\label{thm:onesum}
Let $G$ be a $1$-sum at $h$ of $B_1,\dots,B_M$. For every $\eps$ and $J\ge0$,
\[
S_J(G,h;\eps)=\bigcup_{j_1+\dots+j_M\le J}\bigl(S_{j_1}(B_1,h;\eps)+\dots+S_{j_M}(B_M,h;\eps)\bigr)-(M-1)\eps .
\]
Hence, if every $(B_i,h)$ has property~\textup{(K)}, then so has $(G,h)$, whatever the degree of $h$.
\end{theorem}

\begin{proof}
Colourings $\sigma$ of $G$ correspond bijectively to tuples $(\tau_1,\dots,\tau_M)$ of colourings $\tau_i=\sigma|_{V(B_i)}$ of the $B_i$ that agree at $h$. A vertex $w\ne h$ lies in a unique $B_i$ and $N_G(w)\subseteq V(B_i)$, so $\ell^G_\sigma(w)=\ell^{B_i}_{\tau_i}(w)$ and $w$ has the same condition in $G$ and in $B_i$. Since $E(G)$ is the disjoint union of the $E(B_i)$, $\ell^G_\sigma(h)=\sum_i\ell^{B_i}_{\tau_i}(h)$, and since $h$ is counted $M$ times, $Q(\sigma)=\sum_iQ(\tau_i)-(M-1)\sigma(h)$. So $\sigma$ is counted in $S_J(G,h;\eps)$ if and only if each $\tau_i$ is counted in $S_{j_i}(B_i,h;\eps)$ with $j_i=\ell^{B_i}_{\tau_i}(h)$ and $\sum_ij_i\le J$; this proves the formula. For each $i$ the sets $S_j(B_i,h;\eps)$ are nested in $j$ and constant for $j\ge d_i$, so Lemma~\ref{lem:sumset} applies, and a shift preserves parity intervals.
\end{proof}

So Conjecture~\ref{conj:K} for graphs of maximum degree at most $5$ implies it at the cut vertex of every $1$-sum of such graphs, where $h$ may have any degree.

\begin{remark}[the general single-hub case]\label{rem:singlehub}
For an arbitrary graph with just one hub $h$ (or, more generally, with the Bollob\'as--Scott capacities imposed away from $h$), put $J=\lceil d(h)/2\rceil$ and $S=S_J(G,h;+)$. Colour reversal gives
\[
 \cA(G)=S\cup(-S).
\]
A maximum cut or its reversal gives an admissible colouring with $h$ positive, so $S$ is nonempty. If Conjecture~\ref{conj:K} holds for this rooted graph, then $S$ is a parity interval. In that case $\cA(G)$ is a parity interval if and only if $S\cap\{-1,0,1\}\ne\varnothing$, equivalently if and only if $G$ has a weakly external bisection. The existence of such a charge for an arbitrary one-hub graph is an additional open condition; the block hypotheses in Corollary~\ref{cor:onehub}(iii) are not automatic.
\end{remark}

\begin{corollary}\label{cor:onehub}
Let $G$ be a $1$-sum at $h$ of graphs $B_1,\dots,B_M$ of maximum degree at most $5$, with the capacity $\lceil d/2\rceil$ at every vertex other than $h$. Let $D=d_G(h)=\sum_id_i$, $J=\lceil D/2\rceil$ and $S_+=S_J(G,h;+)$.
\begin{enumerate}
\item[(i)] If every $(B_i,h)$ has property~\textup{(K)}, then $S_+$ is a non-empty parity interval, $S_J(G,h;-)=-S_+$ and $\cA(G)=S_+\cup(-S_+)$.
\item[(ii)] Under the hypothesis of~\textup{(i)}, the following are equivalent: $\cA(G)$ is a parity interval; $G$ has a weakly external bisection; $S_+\cap\{-1,0,1\}\ne\emptyset$.
\item[(iii)] Let $t$ be the number of indices $i$ with $d_i$ odd. If $t\le1$, then $S_+$ contains an element at most $1$. The same holds if $t\ge2$ and all but at most one of the $t$ graphs $B_i$ with $d_i$ odd satisfy
\begin{enumerate}
\item[(E)] some colouring $\tau$ of $B_i$ with $\tau(h)=+$ and $\ell_\tau(h)\le\lfloor d_i/2\rfloor$, in which every vertex other than $h$ is weakly external, has $Q(\tau)\le1$.
\end{enumerate}
\end{enumerate}
\end{corollary}

\begin{proof}
(i) By Theorem~\ref{thm:onesum}, $S_+$ is empty or a parity interval. A maximum cut or its negative has colour $+$ at $h$, and both are weakly external by Observation~\ref{obs:basic}(c), so $S_+\ne\emptyset$. Since $\kappa_+=\kappa_-$, negation preserves admissibility and like-degrees, so $S_J(G,h;-)=-S_+$. A weakly external colouring has $\ell_\sigma(h)\le J$, so $\cA(G)=S_J(G,h;+)\cup S_J(G,h;-)$.

(ii) If $S_+\cap\{-1,0,1\}=\emptyset$, then $S_+$ lies in $[2,\infty)$ or in $(-\infty,-2]$, and $\cA(G)=S_+\cup(-S_+)$ meets both signs but contains no element of $\{-1,0,1\}$; so there is no bisection, and $\cA(G)$ is not a parity interval. If $c\in S_+$ with $|c|\le1$, then the parity intervals $S_+\ni c$ and $-S_+\ni-c$ overlap or are adjacent, so their union $\cA(G)$ is a parity interval, and $c$ gives a bisection.

(iii) For each $i$ we choose a colouring $\tau_i$ of $B_i$ with $\tau_i(h)=+$, every vertex other than $h$ weakly external, and $Q(\tau_i)\le1$. If $d_i$ is even, or $B_i$ is the exceptional odd block (if any), Corollary~\ref{cor:weak} gives a weakly external bisection of $B_i$, which we negate if necessary so that $h$ has colour $+$; then $\ell^{B_i}(h)\le\lceil d_i/2\rceil$, which is $d_i/2$ if $d_i$ is even. For the other odd blocks use~(E), with $\ell^{B_i}(h)\le\lfloor d_i/2\rfloor$. So $\sum_i\ell^{B_i}(h)\le(D-t)/2+[t\ge1]$. If $t=0$ this is $D/2=J$. If $t$ is odd it is at most $(D-t)/2+1\le(D+1)/2=J$. If $t\ge1$ is even, then $t\ge2$ and it is $(D-t)/2+1\le D/2=J$. The glued colouring is therefore weakly external, with $h$ of colour $+$, and its charge is $\sum_iQ(\tau_i)-(M-1)\le1$.
\end{proof}

\computed{} A historical computation reported that Claim~(E) held for every connected graph of maximum degree at most $5$ with at most $10$ vertices and every choice of $h$ (a reported $11{,}568{,}420$ rooted instances at $n=10$). Its complete input inventory and replay logs are unavailable, so the resulting finite-range extension of~(iii) is conditional on that historical report; the general statement remains conditional on~(E).

What~(iii) does not give is an element of $S_+$ that is at least $-1$, which is the other half of~(ii). The proof cannot simply assume a balanced colouring of each block separately. Historical computations reported $7{,}327$ rooted counterexamples to that auxiliary blockwise assertion at order $9$, but the original full logs are not included. \computed{} Historical profile-convolution computations also reported no $1$-sum counterexample among about $7\cdot10^9$ profile combinations with the specified orders and root degree at least $6$ (Appendix~\ref{app:comp}, item~\ref{it:comp}); the complete input inventories for those counts are unavailable, so this is not a certified exhaustive statement.

\subsection{Products}\label{subsec:products}
The Cartesian product $G\mathbin{\square}H$ has vertex set $V(G)\times V(H)$, with $(g,h)\sim(g',h)$ for $g\sim g'$ and $(g,h)\sim(g,h')$ for $h\sim h'$. The following is an easy observation and is probably folklore; product colourings of this kind are standard, and we do not claim novelty for it.

\begin{lemma}\label{lem:product}
Let $\sigma_G$, $\sigma_H$ be colourings of $G$, $H$ and put $\sigma(g,h)=\sigma_G(g)\sigma_H(h)$. Then $\ell_\sigma(g,h)=\ell_{\sigma_G}(g)+\ell_{\sigma_H}(h)$ and $Q(\sigma)=Q(\sigma_G)Q(\sigma_H)$. Consequently, if $\sigma_G$ and $\sigma_H$ are external, so is $\sigma$; if $\sigma_G$ is external and $\sigma_H$ is weakly external, then $\sigma$ is weakly external; and $\sigma$ is a bisection if $Q(\sigma_G)=0$, or $Q(\sigma_H)=0$, or $|Q(\sigma_G)|=|Q(\sigma_H)|=1$.
\end{lemma}

\begin{proof}
Since $\sigma_H(h)=\pm1$, $\sigma(g',h)=\sigma(g,h)$ holds exactly when $\sigma_G(g')=\sigma_G(g)$, and likewise in the second coordinate; this gives the like-degree. Also $\sum_{g,h}\sigma_G(g)\sigma_H(h)=Q(\sigma_G)Q(\sigma_H)$. Write $a=d_G(g)$ and $b=d_H(h)$. Then $\lfloor a/2\rfloor+\lfloor b/2\rfloor\le\lfloor(a+b)/2\rfloor$, and $\lfloor a/2\rfloor+\lceil b/2\rceil\le\lceil(a+b)/2\rceil$.
\end{proof}

\begin{corollary}\label{cor:product}
\begin{enumerate}
\item[(a)] If $F$ has an external colouring of charge $0$, then $F\mathbin{\square}H$ has an external bisection for every graph $H$. In particular $K_2\mathbin{\square}H$ has an external bisection for every graph $H$.
\item[(b)] If $G_1,\dots,G_r$ all have degrees in $\{0,2,4\}$, then $G_1\mathbin{\square}\cdots\mathbin{\square}G_r$ has an external bisection.
\item[(c)] If $G$ has degrees in $\{0,2,4\}$ and $\Delta(H)\le5$, then $G\mathbin{\square}H$ has a weakly external bisection.
\end{enumerate}
\end{corollary}

\begin{proof}
(a) A maximum cut of $H$ is external by Observation~\ref{obs:basic}(c); apply Lemma~\ref{lem:product}. For $F=K_2$ colour the two vertices differently. (b) By Corollary~\ref{cor:weak} each $G_i$ has an external colouring with $|Q|\le1$; apply Lemma~\ref{lem:product} $r-1$ times. (c) Take an external colouring of $G$ and a weakly external colouring of $H$, each with $|Q|\le1$ (Corollary~\ref{cor:weak}).
\end{proof}

This gives external bisections of some $6$-regular graphs: $C_a\mathbin{\square}C_b\mathbin{\square}C_c$, $C_a\mathbin{\square}H$ with $H$ $4$-regular, and the prisms $K_2\mathbin{\square}H$ over $5$-regular graphs $H$; also of $8$-regular graphs such as $H_1\mathbin{\square}H_2$ with $H_1$, $H_2$ $4$-regular. Question~\ref{q:sixreg} for general $6$-regular graphs stays open, and the products say nothing about the interval property.

\subsection{Pinned vertices with caps}\label{subsec:pincap}
An \emph{instance} consists of a graph $G$, a set $P$ of \emph{pinned} vertices with colours $\pi\colon P\to\{\pm\}$ and caps $j\colon P\to\Z_{\ge0}$, and capacities $\kappa_\pm$ on the \emph{free} vertices $F=V\setminus P$ that satisfy~(H1) and~(H2) there. A colouring $\sigma$ extending $\pi$ is \emph{admissible} if every free vertex is admissible and $\ell_\sigma(p)\le j_p$ for every $p\in P$. For a colour $X$ let $r'_X(\sigma)$ be the least number of edges of $G_X(\sigma)$ whose deletion leaves every free vertex $y$ of colour $X$ with degree at most $\kappa_X(y)$ and every pinned $p$ of colour $X$ with degree at most $j_p$. A \emph{free descent} flips a free vertex $x$ with $\ell_\sigma(x)\ge\kappa_\sigma(x)+1$.

\begin{lemma}[charge bound with pinned vertices]\label{lem:pinbound}
Along free descents $\#_+-r'_+$ does not decrease and $\#_++r'_-$ does not increase. Consequently:
\begin{enumerate}
\item[(a)] if $\tau^*$ is admissible and reachable from $\tau$ by free descents, then $Q(\tau^*)\in[Q(\tau)-2r'_+(\tau),\,Q(\tau)+2r'_-(\tau)]$;
\item[(b)] if every free vertex is admissible in $\tau^*$ and the pinned vertices are pairwise non-adjacent, then $r'_X(\tau^*)=\sum_p(\ell_{\tau^*}(p)-j_p)^+$, the sum over the pinned $p$ of colour $X$.
\end{enumerate}
\end{lemma}

\begin{proof}
This is the proof of Lemma~\ref{lem:interval} with the pinned vertices carried along as vertices that never move. Let $x$ be free and eligible, of colour $X$. Its degree in $G_X$ exceeds its cap, so an optimal deletion set contains an edge at $x$, and removing $x$ lowers $r'_X$ by at least $1$. By~(H2) at $x$, $x$ has at most one neighbour of colour $-X$; deleting that edge leaves $x$ isolated in $G_{-X}$, and $0\le\kappa_{-X}(x)$, so $r'_{-X}$ grows by at most $1$. And $\#_+$ changes by exactly $1$, in the right direction. This proves the monotonicity, and~(a) follows since $r'_\pm(\tau^*)=0$. For~(b), every edge of $G_X(\tau^*)$ at a pinned vertex joins it to a free vertex, which is within its cap; so deleting edges at the overloaded pinned vertices is optimal, and each deletion lowers the total overload by exactly $1$.
\end{proof}

Lemma~\ref{lem:pinbound} is the natural tool for Conjecture~\ref{conj:K}. A proof would also need a move that repairs an overloaded pinned vertex, and it must use that only one vertex is pinned: with several pinned vertices the conclusion fails.

\begin{example}[several pinned vertices]\label{ex:multipin}
Let the free vertices be $a,b_1,b_2,b_3$ and, for $i=1,2,3$, let $p_i$ (pinned to $+$, cap $1$) and $q_i$ (pinned to $-$, cap $1$) be adjacent to $a$ and to $b_i$; these are all the edges, so $n=10$. Give every free vertex the capacities $\kappa_\pm=d$, so~(H1) and~(H2) hold on $F$; every pinned cap is at least $d-2=0$. The vertex $p_i$ allows at most one of $a,b_i$ to have colour $+$, and $q_i$ allows at most one to have colour $-$. So exactly one of $a,b_i$ has colour $+$ for each $i$, the free vertices of colour $+$ are $\{a\}$ or $\{b_1,b_2,b_3\}$, and the charges of the admissible colourings are $\{-2,2\}$, which is not a parity interval. A short script confirms this (Appendix~\ref{app:comp}, item~\ref{it:comp}). Its mechanism uses two pinned vertices of opposite colours with two common neighbours. \computed{} With exactly two pinned vertices, in connected graphs of maximum degree at most $5$ with $n\le9$ and the capacity $\lceil d/2\rceil$ at the free vertices, no failure occurs in $3.1\cdot10^8$ tests.
\end{example}

\subsection{Constraints on a vertex set}\label{subsec:covering}
Let $\kappa_+=\kappa_-$, let $U\subseteq V$, and for $k\ge0$ let $\cA_U(k)$ be the set of charges $Q(\sigma)$ of the admissible colourings $\sigma$ with at most $k$ vertices of colour $+$ in $U$.

\begin{lemma}\label{lem:cover}
If $k\ge\lfloor|U|/2\rfloor$, then $\cA_U(k)\cup(-\cA_U(k))=\cA(G;\kappa_+,\kappa_-)$.
\end{lemma}

\begin{proof}
Write $\cA=\cA(G;\kappa_+,\kappa_-)$. Since $\cA_U(k)\subseteq\cA$ and $\cA=-\cA$ (Observation~\ref{obs:basic}(d)), the left side is contained in $\cA$. Conversely, let $\sigma$ be admissible with $p$ vertices of colour $+$ in $U$. If $p\le k$, then $Q(\sigma)\in\cA_U(k)$. Otherwise $p\ge\lfloor|U|/2\rfloor+1$; the colouring $-\sigma$ is admissible since $\kappa_+=\kappa_-$, and it has $|U|-p\le\lceil|U|/2\rceil-1\le\lfloor|U|/2\rfloor\le k$ vertices of colour $+$ in $U$. So $-Q(\sigma)\in\cA_U(k)$.
\end{proof}

The condition $k\ge\lfloor|U|/2\rfloor$ is sufficient but not necessary. Let $G$ consist of four isolated vertices, $U$ two of them and $k=0$; then $\cA_U(0)=\{-4,-2,0\}$, and $\cA_U(0)\cup(-\cA_U(0))=\{-4,\dots,4\}=\cA(G)$, although $0<1=\lfloor|U|/2\rfloor$. In the same way, for the capacity $\lceil d/2\rceil$ at a vertex $h$ we have $\cA(G)=S_{\lceil d(h)/2\rceil}(G,h;+)\cup\bigl(-S_{\lceil d(h)/2\rceil}(G,h;+)\bigr)$, as in Corollary~\ref{cor:onehub}(i). Thus both settings give a decomposition $\cA=X\cup(-X)$. In Conjecture~\ref{conj:Ustar}, the union $\cA$ is already a parity interval by Theorem~\ref{thm:main}, and the question is whether $X$ is one. At a single high-degree hub Conjecture~\ref{conj:K} concerns the capped set $X$ alone; the union $\cA$ need not be assumed an interval.

\subsection{Where the obstructions sit}\label{subsec:obstructions}
\begin{remark}\label{rem:twinhubs}
Each of the three explicit obstructions $K_{2,6}$, $\Theta_{20}$ and $\Gsix$ contains two vertices of degree at least $6$ at distance at most $2$ with at least four common neighbours; in each case the two vertices are twins in a blob. In $K_{2,6}$ they are the two hubs; in $\Theta_{20}$ any two vertices of $X$; in $\Gsix$ the two vertices of $B_1$. Moreover, $\Gsix$ is a $1$-sum at its vertex $B_6$ of degree $6$. One block is the graph on $B_1\cup B_4\cup B_6$, which is $K_{2,6}$ with $B_6$ a vertex of degree $2$; its port profile has a gap, for example $S_1(K_{2,6},B_6;+)=\{0,4\}$. The other block, on $B_0\cup B_2\cup B_3\cup B_5\cup B_6$, has port degree $4$, and $S_j(\cdot,B_6;+)=\{-1\}$ for $j\le2$: it reaches other charges only when $B_6$ has at least three like neighbours. The sumset formula of Theorem~\ref{thm:onesum} applies, but its interval-preservation conclusion cannot be invoked because the first block fails property~(K). Gluings whose result has maximum degree at most $5$ are covered by Theorem~\ref{thm:main}.
\end{remark}

\section{Open problems}\label{sec:open}

The computational observations in this section are evidence for the stated questions and conjectures, not general theorems; Appendix~\ref{app:comp} describes their verification status. The explicit examples below disprove a particular \emph{least-pair charge-window criterion}, not every possible argument involving minimal energy.

\emph{Obstructions to the least-pair charge-window approach.} For sides obtained from a threshold $t$ (side $+$ for sinks with $Q>t$), consider the criterion that there is a mixed lateral pair $P$ of least level with a sink end $\tau_0(P)$ and a sink $\rho$ reachable by a \emph{possibly empty} sequence of descents from its other end $\tau_1(P)$, such that $|Q(\rho)-Q(\tau_0(P))|\le2$. The other end may itself be a sink. For a missing charge, Lemma~\ref{lem:twosinks} excludes pairs with two sink ends, so this convention agrees with the criterion used in the gap argument. The examples below show that the criterion fails for certain thresholds even though the corresponding graphs have admissible colourings at every intermediate charge. For example, in $K_7$ with capacity $3$ and threshold $t=0$, every least mixed pair has two sink ends of charges $-1$ and $1$; the criterion holds by taking an empty descent sequence. Lemmas~\ref{lem:meet}--\ref{lem:top} use arbitrary side assignments, and Lemma~\ref{lem:interval} is independent of sides; the charge-gap hypothesis enters in Lemmas~\ref{lem:twosinks}--\ref{lem:window} through the separation of opposite-side sink charges by at least $4$. The examples therefore rule out a direct extension of that particular charge-window argument, but do not preclude stronger least-level arguments making additional use of the missing-charge hypothesis or other structure.

\subsection{Six-regular graphs}\label{subsec:sixreg}
The first open case of the regular-graph form of the Bollob\'as--Scott conjecture is $d=6$; Yan and Chen are inclined to believe it for all regular graphs~\cite{yan-2024-weak-external-bisections}. By Proposition~\ref{prop:theta} only the existence statement can hold at $d=6$; the interval property fails.

\begin{question}\label{q:sixreg}
Does every $6$-regular graph have an external bisection?
\end{question}

\emph{Evidence.} Every connected $6$-regular graph with $n\le13$ has an external bisection, and $\cA(G)$ is even a parity interval for all of them ($367{,}860$ graphs at $n=13$) and for $1440$ sampled $6$-, $8$- and $10$-regular graphs with $n\le22$. Historical blow-up searches reported no $6$-regular example without an external bisection in their tested ranges. Three explicit $6$-regular examples with a gap have charge set $\{-4,0,4\}$: $\Theta_{20}$, a second graph on $20$ vertices, and one on $24$ vertices (items~\ref{it:evenint} and~\ref{it:theta}). The exact inputs and charge spectra of these examples are retained, but the available records do not certify that the three exhaust all connected-base blow-ups of order at most $9$. So the least order of a $6$-regular graph without the interval property lies between $14$ and $20$, and in every gap graph found, $0\in\cA$.

\emph{Obstruction to the charge-window criterion.} The $6$-regular graph $G_{14}$ on $14$ vertices with graph6 code \mbox{\texttt{M?BDAan\textasciicircum b\{Vguo\}O?}} has $\cA(G_{14})=\{-2,0,2\}$. Every external bisection of $G_{14}$ has cost at least $14$, while the least mixed level for either threshold $t=\pm1$ is $m=12$. At each of the eight least mixed lateral pairs, every sink reachable from the non-sink end has charge at distance at least four from that of the sink end (item~\ref{it:leastpair}). Thus this graph fails the stated least-pair charge-window criterion even though it has an external bisection. The example does not disprove all proofs based on least-level objects; an argument may use the fact that the hypothesised charge is absent, higher-energy colourings, or special structure such as $e(G_+)-e(G_-)=3Q$ in $6$-regular graphs. By Proposition~\ref{prop:theta}, even the general interval property fails for $6$-regular graphs, so an existence proof would need to distinguish the central charge.

\subsection{The floor bound at maximum degree seven and eight}
With $\kappa_f=\lfloor d/2\rfloor+1$, Corollary~\ref{cor:jmyy} gives the bound $\lfloor(d(v)-1)/2\rfloor$ of Ji, Ma, Yan and Yu, with the interval property, for $\Delta\le6$. At $d=7,8$ the capacity $\kappa_f=d-3$ meets~(H1) with one and two units of slack, respectively ($2\kappa_f=d+1$ for $d=7$ and $2\kappa_f=d+2$ for $d=8$), and misses~(H2) by one unit. This is exactly how $\lceil d/2\rceil$ misses~(H2) at $d=6$. At odd $d\le7$, $\kappa_f=\lceil d/2\rceil$, so the floor bound at $d=7$ is the Bollob\'as--Scott bound.

\begin{question}\label{q:floor}
Is the set of charges of the colourings with at most $\lfloor d(v)/2\rfloor+1$ like neighbours at every vertex a parity interval for every graph of maximum degree at most $8$? In particular, does every graph of maximum degree at most $8$ have a bisection in which every vertex $v$ has at least $\lfloor(d(v)-1)/2\rfloor$ external neighbours, and does every $7$-regular graph have a weakly external bisection?
\end{question}

\emph{Evidence.} The answer is yes for every graph with at most $10$ vertices ($12{,}005{,}168$ graphs at $n=10$, every maximum degree), for all $7$-regular graphs with $n\le12$, and for $2377$ sampled graphs with $n\le22$, most of maximum degree $7$ or $8$ (items~\ref{it:jmyy} and~\ref{it:floor}). We know no graph that violates the bound of Ji, Ma, Yan and Yu.

\emph{Obstructions to the charge-window criterion.} Two complete-bipartite constructions give further counterexamples to the particular criterion above.
\begin{itemize}
\item $K_{3,7}$, of maximum degree $7$ (graph6 \texttt{I???F\textasciitilde\}\textasciitilde\_}). Its charge set is $\{-4,-2,0,2,4\}$, a parity interval. The sinks of charge $\pm2$ have cost at least $11$, while the least level is $m=10$ for each threshold $t\in\{-3,-1,1\}$. At each of the $420$ least pairs, every sink reachable from $\tau_1$ lies at charge distance at least $4$ from $Q(\tau_0)$.
\item $K_{5,7}$ plus a $2$-factor on the side of size $7$, which is $7$-regular on $12$ vertices (graph6 \texttt{K?B\textasciitilde vr\{\textasciitilde fu\textasciicircum K}). Its charge set is $\{-2,0,2\}$. The bisections have cost at least $18$, while $m=17$ for $t=\pm1$. Again, at each of the $280$ least pairs, every reachable sink lies at distance at least $4$.
\end{itemize}
In both graphs the vertices of degree $7$ violate~(H2) by one unit. Their positive interval property together with the failure of the charge-window criterion shows only that a direct reuse of Lemma~\ref{lem:window} is insufficient. A proof might use additional information about the assumed gap or different structure; these examples do not establish an impossibility theorem for all least-level approaches.

\subsection{Balanced capacities}
Theorem~\ref{thm:colour} with~(H2) relaxed by one unit fails for unbalanced capacities. On the $7$-vertex graph with graph6 code \texttt{F?\`{}vW} and degrees $2,2,2,1,2,4,5$, the capacity pairs $(\kappa_+,\kappa_-)=(0,3),(3,0),(3,0),(2,0),(0,3),(1,4),(4,2)$ satisfy $\kappa_++\kappa_-\ge d+1$ and $\kappa_\pm\ge\max\{0,d-3\}$ at every vertex. Yet $\cA=\{-3,1\}$.

\begin{question}\label{q:balanced}
Let $\kappa_\pm$ satisfy, at every vertex, $\kappa_+(v)+\kappa_-(v)\ge d(v)+1$, $\kappa_\pm(v)\ge\max\{0,d(v)-3\}$ and $|\kappa_+(v)-\kappa_-(v)|\le1$. Is $\cA(G;\kappa_+,\kappa_-)$ always a non-empty parity interval?
\end{question}

A positive answer would contain Question~\ref{q:floor}, take $\kappa_\pm=\kappa_f$, and would give the Bollob\'as--Scott conjecture for every graph whose degrees are odd and at most $7$. \emph{Evidence:} earlier computations reported no failures for balanced capacities on graphs with $n\le9$ and a sample of graphs with $n=10$, but the complete assignment logs for the cited counts are not included in the accessible historical records. The symmetric case also survives the separately documented samples of Question~\ref{q:floor} (item~\ref{it:floor}). This question replaces a conjecture on gap sizes in an earlier version.

\subsection{Hubs and vertex sets}\label{subsec:hubs}
Call a vertex of degree at least $6$ a \emph{hub}. In all of the explicit obstructions found in the searches described in this paper, two hubs are at distance at most $2$; this is observational evidence, not a necessity theorem (Remark~\ref{rem:twinhubs}).

\begin{conjecture}[distance-$3$ hubs]\label{conj:hub}
If no two vertices of degree at least $6$ in $G$ are adjacent or have a common neighbour, then $\cA(G)$ is a parity interval; in particular $G$ has a weakly external bisection.
\end{conjecture}

The distance $3$ is sharp: the hubs of $K_{2,6}$ are at distance $2$ and $\cA(K_{2,6})=\{-4,0,4\}$, and $K_{2,7}$ plus the edge between its two hubs, of degree $8$ and at distance $1$, has $\cA=\{-5,-1,1,5\}$. By definition, $\cA(G)$ is the union over assignments $\pi$ to the hubs of the charge sets with those hubs pinned to $\pi$ \emph{and still subject to} their like-degree caps $\lceil d/2\rceil$. Lemma~\ref{lem:pin} only gives interval sets when the caps on the pinned vertices are omitted. Hubs at pairwise distance at least $3$ have disjoint closed neighbourhoods, so the mechanism of Example~\ref{ex:multipin} is not available. One possible strategy would be to prove that these capped pinned charge sets are parity intervals and that their union is a parity interval; this is a sufficient route, not a necessary condition. For one hub this would involve Conjecture~\ref{conj:K} together with the separate central-charge condition of Remark~\ref{rem:singlehub}. \emph{Evidence.} \computed{} Historical computations reported parity-interval charge sets for all connected graphs with at most one hub and $n\le10$, for several families of blow-ups and attached gadgets, and for random examples with up to four hubs. They also reported no failure among about $1.46\cdot10^7$ pinned charge tests involving two vertices at distance at least $3$ (item~\ref{it:comp}). The original complete run inventories are unavailable for these large counts; these are unverified historical reports, not a general theorem or a certified exhaustive census.

For a set $U$ of vertices, Lemma~\ref{lem:cover} reduces the interval property of $\cA(G)$ to that of $\cA_U(k)$ up to sign.

\begin{conjecture}[Conjecture~U$^*$]\label{conj:Ustar}
Let $G$ have maximum degree at most $5$, with the capacity $\lceil d/2\rceil$. For every $U\subseteq V(G)$ and every $k\ge\lfloor|U|/2\rfloor$, the set $\cA_U(k)$ of charges of the weakly external colourings with at most $k$ vertices of colour $+$ in $U$ is a parity interval.
\end{conjecture}

By Lemma~\ref{lem:cover}, $\cA_U(k)$ is non-empty. \emph{Evidence.} \computed{} A historical census reported no failure on graphs of maximum degree at most $5$ with $n\le9$, connected or not (a reported $129{,}400{,}320$ pairs $(U,k)$ in the stated range at $n=9$). This mass count was not independently reconstructed from complete inputs and logs. The threshold on $k$ is needed: there are $183$ failures at $n=9$, all with $k<\lfloor|U|/2\rfloor$; for example, on the graph with graph6 code \texttt{G?B@\textasciitilde o}, $U=\{0,1,5,7\}$ and $k=1$ give $\cA_U(1)=\{-4,0\}$. The symmetric capacity is needed too: on the graph with graph6 code \texttt{E?ro} (edges $04,05,14,15,25,35$), the capacities $\kappa_+=(1,0,1,1,2,4)$ and $\kappa_-=(2,2,0,0,0,3)$ satisfy~(H1) and~(H2), and $U=\{2,3,4,5\}$ with $k=2$ gives $\{-2,2\}$, while $\cA=\{-2,0,2\}$.

\subsection{Small counterexamples}
No graph covered by~\cite[Proposition~1.2]{ji-2019-judicious-bipartitions} has maximum degree less than $16$. If $r_1<r_2<r_3$ satisfy its hypotheses, then $r_1\ge3$ and the maximum degree of $K_{r_1,r_2,r_3}$ is $r_2+r_3$. The value $r_2+r_3\le14$ would force $(3,5,7)$ or $(3,5,9)$, which are excluded, since $7=\lfloor15/2\rfloor$ and $9=\lceil17/2\rceil$.

\begin{question}\label{q:order}
What is the least number of vertices of a connected graph of maximum degree $6$ without a weakly external bisection, and of a connected graph of any maximum degree without one?
\end{question}

For the first number, the historically logged census of $181{,}678{,}419$ connected graphs with $11$ vertices and $\Delta\le6$ (Appendix~\ref{app:comp}, item~\ref{it:census6}) and the explicit $18$-vertex example put it between $12$ and $18$, conditional on trusting that historical run without rerunning it. A corresponding historical $n\le10$ census and the $14$-vertex constructions suggest that the second number lies between $11$ and $14$; these computational lower bounds are not part of our analytic proofs. The least $d$ such that some $d$-regular graph has no weakly external bisection is at least $6$, by Corollary~\ref{cor:weak}, and at most $10$, by two computer-verified $10$-regular examples on $38$ vertices~\cite[Remark~4.5]{shapko-2026-regular-companion}. The construction in~\cite[Theorem~2(2)]{shapko-2026-regular-companion} gives an upper bound of $14$ by hand.

\emph{Further questions.} The algorithmic interpolation problem under~(H1)--(H2) is resolved by Theorem~\ref{thm:all-degree-algo}, while extreme-charge optimisation is NP-hard by Proposition~\ref{prop:np-hard}. Does Theorem~\ref{thm:main} hold for loopless multigraphs? For connected $4$-regular loopless multigraphs with $n\le10$ it does (item~\ref{it:gap}).

\section*{Use of AI tools}
We used generative AI assistants, including ChatGPT (OpenAI) and Claude
(Anthropic), to explore proof strategies, develop and review mathematical
arguments, assist with computational experiments and code, and prepare
this manuscript. The authors directed the research by updating the
assistants' instructions as the work progressed. Each author takes full
responsibility for the content and results of this paper.

\appendix
\section{A second proof of Corollary~\ref{cor:ZZ}}\label{app:ZZ}

\begin{remark}[the $4$-regular case suffices]\label{rem:ZZalt}
The first statement of Corollary~\ref{cor:ZZ}, in its $2$-degenerate form, also follows from Corollary~\ref{cor:bisection} and~\cite[Theorem~3.5]{zhang-2021-equitable-partition-networks}. Let $\Delta(G)\le4$, let $G_4$ be the union of the $4$-regular components of $G$, and let $G'=G-V(G_4)$. First, $G'$ is $3$-degenerate. Otherwise some non-empty subgraph $F$ of $G'$ has minimum degree at least $4$; then every vertex of $F$ has degree $4$ in $F$ and in $G$, so $F$ is a union of $4$-regular components of $G$, contrary to $F\subseteq G'$. So~\cite[Theorem~3.5]{zhang-2021-equitable-partition-networks}, with $d=2$ and $k=2\ge\max\{\lceil\Delta(G')/3\rceil,2\}$, splits $V(G')$ into two sets of sizes differing by at most one, each inducing a $2$-degenerate graph. Corollary~\ref{cor:bisection}, which needs no connectivity, splits $V(G_4)$ into two such sets inducing graphs of maximum degree at most $2$. If both parts have odd order, give their larger classes different colours. There are no edges between $G'$ and $G_4$, and a disjoint union of $2$-degenerate graphs is $2$-degenerate. So the two colour classes form an equitable $2$-degenerate $2$-colouring of $G$. The results of Yan and Chen supply the step for $G_4$ only under their extra conditions.
\end{remark}

\section{Computations}\label{app:comp}

No proof of Theorems~\ref{thm:main} and~\ref{thm:colour} uses a computation. The computations below check particular finite examples and support Section~\ref{sec:open}. Some large census counts were obtained in earlier runs and have \emph{not} all been rerun during the preparation of this version. We distinguish complete graph classes from sampled graph/capacity inputs, and indicate where the archived replay records support a stated count. The ancillary documentation contains historic experiments from an earlier Paper II source bundle as well as independent checks of the explicit examples; archived logs should not be read as a fresh reproduction of all the statements of this appendix. The explicit constructions in Sections~\ref{sec:even} and~\ref{sec:open} have separate checking code.

\emph{Finite capacity domains.} For the interval and bisection properties under~(H1)--(H2), it suffices to take capacities in $\max\{0,d(v)-2\}\le\kappa_\pm(v)\le d(v)$ with sum at least $d(v)$. Indeed replacing every $\kappa_X(v)$ by $\min\{\kappa_X(v),d(v)\}$ preserves admissibility since $\ell_\sigma(v)\le d(v)$, and preserves both hypotheses: if either capacity was truncated, the truncated value is $d(v)$ and the other is nonnegative. It also preserves the eligible flips and the point $\theta(v)$ of Section~\ref{subsec:energy}, hence the energy and descent graph. For the balanced-capacity question (Question~\ref{q:balanced}), the safe finite domain is instead the truncated range $\max\{0,d-3\}\le\kappa_\pm\le d+1$ with $\kappa_++\kappa_-\ge d+1$ and $|\kappa_+-\kappa_-|\le1$; truncation at $d+1$ preserves all three conditions. A count is exhaustive over capacity assignments only when the corresponding code actually enumerated every pair in its declared finite domain; the presence of a normalization lemma alone does not establish that a run was exhaustive.

\begin{enumerate}
\item\label{it:Bplus}
\emph{Theorem~\ref{thm:main}, $\Delta\le4$.} No gap in $\cA(G)$ and a weakly external bisection for all graphs with $n\le11$ ($868{,}311$ at $n=11$) and $2076$ random graphs with $12\le n\le26$. Under the external rule there are $243$ and $43$ graphs without the interval property at $n=10,11$. Capacities between $\lceil d/2\rceil$ and $2$ on all graphs with $\Delta\le4$, $4\le n\le10$: $552{,}466$ tests, no gap.
\item\label{it:lemtest}
\emph{Lemmas of Section~\ref{sec:proof}.} For random and threshold sides: $1{,}896{,}850$ least mixed pairs on graphs with $\Delta\le4$, $n\le10$; $4{,}553{,}452$ on connected graphs with $\Delta\le5$, $n\in\{8,9\}$; $1{,}399{,}674$ on connected $4$-regular graphs, $6\le n\le12$; $6{,}696{,}411$ for random capacity pairs with $\Delta\le5$, $n\le9$, and about $4.5\cdot10^6$ with $n\le16$, mostly $\Delta\ge6$. There is no violation. Lemma~\ref{lem:interval} holds on all $8{,}658{,}544$ colourings of the graphs with $\Delta\le4$, $4\le n\le9$. Controls: with capacity $\lfloor d/2\rfloor$ at $n=8$, $743$ violations of Lemma~\ref{lem:nomixed} and $1134$ of Lemma~\ref{lem:sink}. Above the least level, Lemma~\ref{lem:top} fails at $1{,}135{,}513$ pairs ($n=8$). At $\Delta=6$, $n=8$, the window fails at $1{,}408$ pairs ($320$ in $K_{2,6}$). With $\theta=\kappa_+$ in place of the nearest point, the window of Remark~\ref{rem:shortcut} fails $45$ times at $n=7$.
\item\label{it:gap}
\emph{$4$-regular graphs.} Every connected $4$-regular graph with $6\le n\le15$ has an external bisection ($805{,}491$ at $n=15$); none with $8\le n\le14$ has a gap; nor does any connected $4$-regular loopless multigraph with $3\le n\le10$.
\item\label{it:d5charges}
\emph{$\Delta\le5$ and small graphs.} $\cA(G)$ is a parity interval for every connected graph with $\Delta\le5$, $n\le10$ ($1{,}156{,}842$ at $n=10$). Every connected $5$-regular graph with $n\le14$ ($3{,}459{,}383$ at $n=14$) and every connected graph with $n\le10$ ($11{,}716{,}571$ at $n=10$) has a weakly external bisection. Among complete multipartite graphs with at most four parts and $n\le21$, exactly $K_{3,5,11}$, $K_{3,5,13}$ and $K_{5,7,9}$ have none. Exactly seven connected graphs with $n\le10$ have a charge set that is not a parity interval, all derived from $K_{2,6}$, $K_{2,7}$, $K_{2,8}$. The sets $\cA(K_{2,k})$, $2\le k\le10$, were computed from all colourings.
\item\label{it:collem}
\emph{Theorem~\ref{thm:colour}.} Historic finite tests used the domain $\max\{0,d(v)-2\}\le\kappa_\pm(v)\le d(v)$, $\kappa_++\kappa_-\ge d(v)$, exactly as defined by mode \texttt{k3} in \texttt{experiments/halfext/kill.cpp}. The exhaustive runs cover connected graphs of maximum degree at most $4$ on $7$ vertices, connected graphs of maximum degree at most $5$ on $4$--$6$ vertices and of degree exactly $5$ on $7$ vertices, and connected graphs of degree exactly $6$ on $7$ vertices; additional tests on $8$--$9$ vertices use sampled capacities. Together with a distinct restricted-range mode \texttt{conj} for $n=8,9$, the archived run summaries record over $1.8\cdot10^9$ finite assignments, with no empty or non-interval charge set. These are historical counts, not a fresh full rerun; the precise commands, sampling seeds and per-range counts are in \texttt{anc/historical/experiments/halfext/RUNS.txt}. With~(H2) dropped there are gaps from $n=4$ on, and the stars of Remark~\ref{rem:sharp}(ii), $3\le d\le7$, behave as stated. Every connected cubic graph with $n\le16$ has bisections of both orientations as in Corollary~\ref{cor:halfext}.
\item\label{it:algo}
\emph{Theorem~\ref{thm:algo}.} An implementation with assertions for the excluded branches finds all $57{,}289$ targets for random capacity pairs on connected graphs with $\Delta\le5$, $n\in\{7,8\}$, and the target in $1200$ runs with $20\le n\le160$. The level decreases strictly in each of $60{,}055$ rounds.
\item\label{it:deg6}
\emph{Proposition~\ref{prop:deg6} and connected-base blow-ups.} With $B_0,\dots,B_6$ numbered consecutively, $\Gsix$ has graph6 code
\begin{center}
\small\texttt{Qw???B\_E?oB?E?E?[wFM?xo?\textasciicircum\_?}
\end{center}
A direct checker enumerates all $2^{18}$ colourings and the $630$ blob-count vectors for an equal split, finding no bisection; independent counts for charges $-6,-4,-2,2,4,6$ are $1,61,714,714,61,1$. Historical blow-up searches used \emph{connected} base graphs. Runs for $\Delta\le5$ covered bases with $2\le k\le7$, allowing clique or independent blobs with maximum blob size $6$. For $\Delta\in\{6,7\}$, analogous documented runs covered connected bases $3\le k\le7$ with blob sizes at most $8$ (with smaller bases checked in separate runs). The separate exhaustive run for $k=8$ used $\Delta=6$ \emph{exactly}, maximum blob size $6$ and both blob types; it did not cover $\Delta=7$ at $k=8$. In these documented historical ranges, the reported failures at degrees $6$ and $7$ are isomorphic to $\Gsix$; no failure at $\Delta\le5$ was reported. Commands, output counters and the distinction from a $k=9$ independent-blob-only search are in \texttt{anc/historical/experiments/deltastar/RUNS.txt}. Neither disconnected bases nor unrun parameter ranges are covered by these conclusions.
\item\label{it:census6}
\emph{Question~\ref{q:order}.} A historical full run reported that all $181{,}678{,}419$ connected graphs with $n=11$ and $\Delta\le6$ have a weakly external bisection. The checker \emph{source code}, build/run command and summary log (with zero failures and zero aborts) are preserved in \texttt{anc/historical/experiments/deltastar/}; the full census was not rerun here and a precompiled executable is not included. A separate historical blow-up search produced $14$ graph6 records with $\Delta=8$ and no weakly external bisection: two records of order $14$ and twelve of order $20$, representing exactly one isomorphism class at each order. The order-$14$ class gives the upper bound in Question~\ref{q:order}; the saved records are in \texttt{anc/historical/experiments/deltastar/d8.g6}.
\item\label{it:evenint}
\emph{Even degree.} No gap for all connected $6$-regular graphs with $7\le n\le13$ and $8$-regular graphs with $9\le n\le13$, nor in $1440$ sampled $6$-, $8$-, $10$-regular graphs with $n\le22$. Every connected $8$-regular graph with $n\le12$ has an external bisection. Property~(P) fails for $0$, $32$, $47$, $2160$ and $280{,}851$ pairs in connected $6$-regular graphs with $n=9,\dots,13$. Proposition~\ref{prop:N2} was checked for ten pairs $(k,r)$ with $k\le5$.
\item\label{it:theta}
\emph{Proposition~\ref{prop:theta} and explicit gap graphs.} For $\Theta_{20}$, the analytical proof and independent enumeration of all $2^{20}$ colourings give $\cA=\{-4,0,4\}$; its $6$-regularity, bipartiteness, connectivity and vertex-connectivity $6$ are also checked separately. Two further recorded $6$-regular gap examples have the same charge set. The second order-$20$ example is recorded in \texttt{anc/companion20.g6} (one external colouring at each of charges $-4$ and $4$, and $5{,}826$ at charge $0$); a complete census showing that these are the \emph{only} such blow-ups in all connected base graphs with at most $9$ vertices is \emph{not} certified by the replay records here. The $24$-vertex example is the independent-blob blow-up of the $9$-vertex base with graph6 code \verb|H?`D@pS| and blob sizes $(4,2,2,2,2,2,4,2,4)$ in graph6 vertex order. The complete graph6 code is saved verbatim in \texttt{anc/graph24.g6}. The graph is $6$-regular, and a fresh full enumeration of its $2^{24}$ colourings gives exactly $16$, $22{,}212$ and $16$ external colourings at charges $-4$, $0$ and $4$, with no other charges; see \texttt{anc/graph24.g6} and \texttt{anc/check\_24\_vertices.cpp}. The base graph code alone does not determine the witness without the blob sizes.
\item\label{it:jmyy}
\emph{Corollary~\ref{cor:jmyy}.} With capacity $\lfloor d/2\rfloor+1$: for all graphs with $n\le10$ ($12{,}005{,}168$ at $n=10$, every maximum degree) and all $6$-regular graphs with $n\le12$, every charge set is a non-empty parity interval containing $0$ or $\pm1$, and likewise in $120$ random graphs with $\Delta\le6$ and $12\le n\le26$; each of $600$ random graphs with $\Delta\le6$ and $20\le n\le40$ has such a bisection. Controls under the Bollob\'as--Scott capacity: $\Gsix$, $K_{3,5,11}$ and $K_{5,7,9}$ have no weakly external bisection, while $K_{2,6}$ has an external bisection but fails the parity-interval property. Under $\kappa_f=\lfloor d/2\rfloor+1$, the respective charge sets are $\{-4,-2,0,2,4\}$, $\{-7,-5,-3,-1,1,3,5,7\}$, and $\{-9,-7,-5,-3,-1,1,3,5,7,9\}$ for $K_{2,6}$, $K_{3,5,11}$ and $K_{5,7,9}$. All three have bisections and parity-interval charge sets, as checked by exact finite blob-count enumeration in \texttt{anc/check\_capacity\_controls.py}.
\item\label{it:floor}
\emph{Questions~\ref{q:floor} and~\ref{q:balanced}.} Reported tests of symmetric capacities $\kappa\in[\max\{\kappa_f,d-3\},d]$ and balanced pairs on graphs of order at most $9$, and selected graphs of order $10$ (the earlier summary listed $8{,}789{,}376$ and $17{,}578{,}752$ tests at $n=9$, and $269{,}500$ graphs at $n=10$; their complete input logs were not located in the supplied historic bundle, so these numbers are not independently certified here); symmetric capacities, among them $\kappa_f$, on $2377$ graphs with $n\le22$ (random with $\Delta\in\{7,8\}$, $6$-, $7$-, $8$-regular, blow-ups, multipartite); and $\kappa_f$ on all $7$-regular graphs with $n\le12$ plus $985$ random ones with $n\le22$. There is no empty set and no non-interval. Random unbalanced pairs: $5$ non-intervals among $870{,}080$ tests with $n\le8$, all with lopsided pairs at vertices of degree $3$ to $5$, among them \texttt{F?\`{}vW}.
\item\label{it:leastpair}
\emph{Least pairs (Section~\ref{sec:open}).} The historical checker \texttt{saddle2.cpp} (in ancillary directory \texttt{evenreg/}) defines success as a least mixed lateral pair with a sink at one end and a sink reachable from the other by \emph{possibly empty} descents. In particular it counts pairs with two sink ends, as required for thresholds at which there is no missing charge. The archived aggregate output for orders 9 through 12 in \texttt{saddle2\_r6\_le12.out} summarizes connected $6$-regular graphs of these orders (a total of $8+42+414+15{,}816$ graph/threshold instances), reporting minimum charge jump $2$ throughout. A larger historical summary gives $983{,}390$ thresholds, $17{,}253{,}614$ least pairs and $23{,}440$ failures of the stronger \emph{every-pair} criterion at order $13$, but the raw per-threshold least-pair log for order $13$ is not in this archive; these counts are not independently certified. The explicit $K_7$ test at threshold $0$ illustrates the need to admit two sink ends. The independently checked $G_{14}$ fails the \emph{some-pair} criterion at both thresholds $t=\pm1$, with $8$ least pairs at each. With floor capacity, the criterion likewise fails at every least pair for $K_{3,7}$ at thresholds $-3,-1,1$ ($420$ pairs each) and for the explicit $7$-regular $K_{5,7}$-plus-$2$-factor example at thresholds $\pm1$ ($280$ pairs each). \texttt{anc/check\_least\_levels.py} reports these minima and the least sink costs by charge.
\item\label{it:domatic}
\emph{Corollaries~\ref{cor:sizes} and~\ref{cor:domatic}.} These corollaries have analytic proofs. Selected small instances are independently checked in \texttt{anc/check\_paper\_b.py}. Earlier historical summaries reported tests over connected graphs with minimum degree at least $2$ through $n=10$, as well as examples obstructing a direct single-vertex size-increasing move and instances requiring changes at more vertices. The originally reported counts $9{,}808{,}209$ graphs, $20{,}805$ local obstructions and a maximum displacement of $7$ are not certified by the files currently supplied: the complete graph inputs, domatic-size checker and raw result logs have not been identified. No conclusion in the main proof depends on these historical totals. The saved \texttt{neighbours1/} files primarily concern external bisections, not a full reproduction of the domatic enumeration.
\item\label{it:comp}
\emph{Section~\ref{sec:comp} and Section~\ref{subsec:hubs}.} The following extensive figures are historical summaries; complete input inventories and replay logs for every listed run (especially multi-billion profile combinations) are not present in the accessible historical bundle, and these figures are not independently certified for this revision. Conjecture~\ref{conj:K}: all connected graphs with $\Delta\le5$ and $n\le10$, every vertex $h$, both colours and every cap $j\le d(h)$ ($6{,}050{,}472$ tests at $n=9$ and $106{,}163{,}576$ at $n=10$; for $n\le7$ cross-checked by an independent program), and all connected graphs with exactly one vertex of degree at least $6$ and $n\le10$, at that vertex ($2{,}351{,}892$ graphs, $34{,}774{,}910$ tests); no set is a non-empty non-interval. Two pinned vertices with caps, in connected graphs with $\Delta\le5$ and $n\le9$, adjacent, with a common neighbour or at distance at least $3$: $3.1\cdot10^8$ tests, no failure ($1.46\cdot10^7$ at distance at least $3$). Example~\ref{ex:multipin} is checked by a script over all colourings of the free vertices. Claim~(E) of Corollary~\ref{cor:onehub}: all connected graphs with $\Delta\le5$ and $n\le10$, every root ($11{,}568{,}420$ roots at $n=10$); the per-block balanced claim fails for $7{,}327$ rooted graphs with $n=9$. $1$-sums: port profiles of rooted connected graphs with $\Delta\le5$ ($3{,}336$ distinct profiles for $n\le9$, $382$ for $n\le7$) were combined by exact convolution, $5{,}189{,}501$ and $6{,}189{,}343{,}291$ combinations of two and three pieces with $n\le9$ and $900{,}998{,}610$ of four pieces with $n\le7$, root degree at least $6$; $169$ sampled combinations were expanded to graphs and recomputed vertex by vertex. Conjecture~\ref{conj:hub}: the samples listed after it, with charge sets computed by a frontier dynamic program and cross-checked against a second program on $240$ graphs with $n\le22$. Conjecture~\ref{conj:Ustar}: all graphs with $\Delta\le5$ and $n\le9$ ($84{,}245$ graphs at $n=9$; for $n\le6$ cross-checked by an independent program); controls: the charge sets of $K_{2,6}$, $\Theta_{20}$, $\Gsix$ and the seven graphs of item~\ref{it:d5charges} are reproduced, and every gap detector fires on $K_{2,6}$.
\end{enumerate}

\bibliographystyle{amsplain}
\bibliography{refs}

\end{document}